\documentclass[<opyions>]{elsarticle}
\usepackage{amssymb}
\usepackage{graphicx}
\usepackage{subcaption}
\usepackage{epstopdf}
\usepackage{extarrows}
\usepackage{fancyhdr}
\usepackage{amsthm}
\usepackage{extarrows}
\usepackage{caption}
\usepackage{float}
\usepackage{algorithm}
\usepackage{algorithmic}
\usepackage{multirow}
\usepackage{amsmath}
\usepackage[numbers]{natbib}
\usepackage{graphicx}
\usepackage{amsmath} %guanzhen
\usepackage{amsfonts} %guanzhen
\usepackage{mathrsfs} %guanzhen
\usepackage{booktabs} %guanzhen
\usepackage{color} %guanzhen

\usepackage{color}
\usepackage[hidelinks]{hyperref}

\usepackage[toc,page,title,titletoc,header]{appendix}
\usepackage{appendix}
\theoremstyle{definition}

\theoremstyle{definition}
\usepackage{hyperref}
\usepackage{latexsym, bm}
\usepackage{fancyhdr}
\usepackage{mathrsfs}
\usepackage{wasysym}
\usepackage{float}
\usepackage{titlesec}
\usepackage{pgfplots}
\usepackage{tikz}
\usepackage{natbib}
\biboptions{numbers,sort&compress}

\usetikzlibrary{arrows,shapes,positioning}
\usetikzlibrary{decorations.markings}
\tikzstyle arrowstyle=[scale=1]
\tikzstyle directed=[postaction={decorate,decoration={markings,
    mark=at position .65 with {\arrow[arrowstyle]{stealth}}}}]
\tikzstyle reverse directed=[postaction={decorate,decoration={markings,
    mark=at position .65 with {\arrowreversed[arrowstyle]{stealth};}}}]

\newtheorem{lemma}{Lemma}[section]
\newtheorem{theorem}{Theorem}[section]

\newtheorem{remark}{Remark}[section]

\allowdisplaybreaks
\begin{document}
	
\begin{frontmatter}
\title{{\bf A Conservative Mixed Virtual Element Method for the Nonlinear Schrödinger Equation}}

\author{Xianxian Cao$^{1}$}

\author{Zhen Guan\corref{cor1}$^1$}
\ead{zhenguan1993@foxmail.com}

\author{Meng Li$^{2}$}

\author{Junjun Wang$^1$}

\cortext[cor1]{Corresponding author.}

\address{$^1$School of Mathematics and Statistics, Pingdingshan University, Pingdingshan, 467000, China}

\address{$^2$School of Mathematics and Statistics, Huazhong University of Science and Technology, Wuhan 430074, China}

\begin{abstract}
		In this paper, we develop a fully discrete mixed virtual element method for the two-dimensional nonlinear Schrödinger equation on polygonal meshes. The method combines an $H(\operatorname{div})$-conforming virtual element space with the leapfrog time discretization. For the first time, a series of discrete functional inequalities are established and rigorously proved in the mixed virtual element framework considered here. Based on these inequalities, we derive an unconditional optimal error estimate for the scalar variable without any coupling condition between the spatial mesh size $h$ and the time step $\tau$. Numerical experiments on different types of meshes verify the theoretical convergence rates and demonstrate the mass and energy conservation properties of the proposed method.
	\end{abstract}
\end{frontmatter}
\thispagestyle{empty}

\numberwithin{equation}{section}
\section{Introduction}\label{section01}
This paper is concerned with the design and analysis of a mixed virtual element (MVEM) discretization of the cubic nonlinear Schrödinger (NLS) equation in two dimensions on a bounded convex polygonal domain $\Omega\subset\mathbb{R}^2$:
\begin{equation}
	\label{eq:intro-nls}
	\begin{cases}
		\text{i}u_t+\Delta u+\lambda|u|^2u=0,
		&(\boldsymbol{x},t)\in\Omega\times(0,T],\\
		u(\boldsymbol{x},t)=0,
		&(\boldsymbol{x},t)\in\partial\Omega\times(0,T],\\
		u(\boldsymbol{x},0)=u_0(\boldsymbol{x}),
		&\boldsymbol{x}\in\Omega,
	\end{cases}
\end{equation}
where $T>0$ is a given final time, $u=u(\boldsymbol{x},t)$ is the complex-valued wave function, $\Delta$ is the Laplace operator in $\mathbb{R}^2$, $\lambda\in\mathbb{R}$ is a constant measuring the strength and sign of the nonlinearity (the focusing regime corresponds to $\lambda>0$ and the defocusing one to $\lambda<0$), and $u_0$ is the initial datum. The cubic term $|u|^2u$ models the self-interaction of the wave field, while the homogeneous Dirichlet condition prescribes vanishing boundary values for all $t\in(0,T]$.

It is well known that the model above admits two conservation laws, namely, mass and energy. More precisely, for all $t\in[0,T]$,
\begin{equation}
	\label{eq:mass-conservation1}
	M(t):=\int_\Omega |u(\boldsymbol{x},t)|^2\,\text{d}\boldsymbol{x}
	=M(0),
\end{equation}
and
\begin{equation}
	\label{eq:energy-conservation1}
	E(t):=\int_\Omega
	\left(
	|\nabla u(\boldsymbol{x},t)|^2
	-\frac{\lambda}{2}|u(\boldsymbol{x},t)|^4
	\right)\text{d}\boldsymbol{x}
	=E(0).
\end{equation}
In fact, both identities are obtained by multiplying the equation by $\overline{u}$ and $\overline{u}_t$, respectively, and integrating by parts over $\Omega$. The boundary terms vanish because $u=0$ on $\partial\Omega\times(0,T]$, which also implies that $u_t=0$ there.

Numerically, various methods have been developed for solving the nonlinear Schrödinger equation, including finite difference methods, finite element methods, discontinuous Galerkin methods, and spectral methods. For instance, Gong et al. \cite{Gong2017} developed a conservative Fourier pseudo-spectral method for the two-dimensional NLS equation and established optimal error estimates. Zhang et al. \cite{Zhang2017} proposed a conservative local discontinuous Galerkin method and investigated the discrete mass and energy conservation properties. Hong et al. \cite{Hong2018} further established optimal error estimates for a conservative local discontinuous Galerkin method with generalized alternating numerical fluxes. In addition, Besse et al. \cite{Besse2021} analyzed energy-preserving relaxation methods, while Deng et al. \cite{Deng2021} developed second-order scalar auxiliary variable schemes for the NLS equation. Zouraris \cite{Zouraris2023} derived optimal error estimates for the relaxation finite difference scheme. Asadzadeh and Zouraris \cite{Asadzadeh2024} investigated the convergence of a linearly implicit finite element method. Bai et al. \cite{Bai2024} proposed high-order mass- and energy-conserving methods based on Gauss collocation, and Li and Li \cite{LiLi2024} developed multiple relaxation exponential Runge--Kutta methods that preserve several discrete invariants. More recently, Li et al. \cite{LiShiZhong2024} studied local discontinuous Galerkin methods combined with multistep implicit-explicit time discretization, while Zhou et al. \cite{Zhou2025} constructed a decoupled linear relaxation-type compact finite difference scheme with mass and energy conservation properties. Other related developments include multilevel finite element methods for generalized NLS equations \cite{Xu2025}, fully discrete hybridizable discontinuous Galerkin methods \cite{LiWangHDG2026}, and two-grid finite element algorithms for stationary cubic NLS equations \cite{TianWang2026}. Numerical analysis has also been extended to more general nonlinearities, such as the logarithmic Schrödinger equation; see \cite{LiWangZhao2026}.

Mixed finite element methods provide an alternative framework for the numerical approximation of partial differential equations, particularly when accurate approximations of both the primary variable and its flux are required. By introducing the flux as an independent variable, mixed formulations provide additional flexibility in the construction of discrete spaces and the analysis of numerical errors. Gao and Qiu \cite{GaoQiu2018} established a discrete embedding inequality for mixed finite element methods and applied it to the error analysis of nonlinear parabolic equations. Yang and Shi \cite{YangShi2020} investigated superconvergence properties of the lowest-order rectangular Raviart--Thomas element for semilinear parabolic equations.

 In recent years, the virtual element method has attracted considerable attention because of its flexibility in handling general polygonal meshes. Unlike conventional finite element methods, VEM does not require explicit construction of local basis functions, since the discrete bilinear forms and projection operators can be computed using suitable degrees of freedom. The interpolation and stability properties of edge and face virtual element spaces of general order were studied by Beirão da Veiga et al. \cite{BeiraoDaVeiga2022}. In the context of nonlinear Schrödinger equations, Li et al. \cite{LiZhaoWangChen2021} developed conforming and nonconforming conservative virtual element methods and established their conservation and optimal convergence properties. Subsequently, Guo et al. \cite{GuoChenLiang2024} proposed a mass- and energy-conserving relaxation virtual element method on polygonal meshes. These works have provided important foundations for the application of virtual element methods to nonlinear Schrödinger equations. Nevertheless, the construction and unconditional error analysis of mixed virtual element discretizations combined with leapfrog time stepping remain worthy of further investigation.

The main contributions of this paper are twofold. The first contribution of this paper is the construction of a fully discrete mixed virtual element method for the nonlinear Schrödinger equation on general polygonal meshes. The spatial discretization is based on an $H(\operatorname{div})$-conforming virtual element space and a discontinuous polynomial space. By introducing a discrete gradient operator through a suitable discrete bilinear form, we establish a mixed formulation that treats the scalar variable and its flux within a unified framework. Furthermore, the leapfrog scheme is adopted for the temporal discretization. The resulting method is applicable to general polygonal meshes and allows the use of arbitrary polynomial degrees. This provides a flexible mixed virtual element framework for the numerical approximation of nonlinear Schrödinger equations.

The second contribution is the development of a discrete functional analysis framework for establishing unconditional optimal error estimates. In particular, we provide complete proofs of several essential inequalities for the mixed virtual element spaces, including a discrete Ladyzhenskaya inequality, a discrete embedding estimate, and an inverse inequality for the virtual element functions. We also establish the control of the discontinuous Galerkin-type norm by the discrete gradient operator. To the best of our knowledge, these inequalities, together with their complete derivations, have not been systematically established in the existing literature for the mixed virtual element setting considered in this paper. These results play a crucial role in controlling the nonlinear terms in the error analysis. By combining them with the shift inequality and the discrete Gronwall inequality, and considering separately the two cases $\tau\leq h$ and $\tau>h$, we derive an unconditional optimal error estimate without imposing any coupling condition between the spatial mesh size $h$ and the time step $\tau$. The theoretical result is further supported by numerical experiments on different types of meshes.

The remainder of this paper is organized as follows. In Section 2, we introduce the mixed virtual element spaces and present the fully discrete scheme based on the leapfrog time discretization. We also establish several useful inequalities, which play an essential role in the subsequent error analysis. Based on these results, we derive the unconditional optimal error estimates for the proposed scheme without imposing any coupling condition between the spatial mesh size $h$ and the time step $\tau$. Section 3 presents numerical experiments to verify the theoretical convergence rates and investigate the mass and energy conservation properties of the proposed method on different types of meshes. Finally, Section 4 concludes the paper with a summary of the main results and some remarks on future work.
\section{The fully discrete mixed virtual element scheme}\label{section02}
\subsection{Function Spaces}\label{2.1}
Unless stated otherwise, all functions and function spaces below are complex-valued. Let $D$ be an open subset of $\Omega$. For an integer $m\geq 0$ and a real number $1\leq p\leq\infty$, we denote by $|\cdot|_{m,p,D}$ and $\|\cdot\|_{m,p,D}$ the semi-norm and the norm of the Sobolev space $W^{m,p}(D)$, respectively. When $p=2$, we set $
H^m(D):=W^{m,2}(D)
$
and abbreviate the corresponding semi-norm and norm to $|\cdot|_{m,D}$ and $\|\cdot\|_{m,D}$. By $H_0^m(D)$ we mean the closure of $C_0^\infty(D)$ with respect to the norm $\|\cdot\|_{m,D}$. The notation $(\cdot,\cdot)_D$ stands for the inner product of $L^2(D)$, and $\|\cdot\|_D$ for the associated norm. If $D=\Omega$, the subscript $\Omega$ is suppressed in all the norms, semi-norms and inner products above. We remark that the notation introduced above also applies to vector-valued and tensor-valued functions.

For a complex Banach space $X$ and a strongly measurable mapping $v:(0,T)\to X$, the Bochner space is defined by
\[
L^p((0,T);X)
:=
\left\{
v:\|v\|_{L^p((0,T);X)}<\infty
\right\},
\]
where the norm is given, for $1\leq p\leq\infty$, by
\[
\|v\|_{L^p((0,T);X)}
:=
\begin{cases}
	\displaystyle
	\left(\int_0^T\|v(t)\|_X^p\,dt\right)^{1/p},
	&1\leq p<\infty,\\[2mm]
	\displaystyle
	\operatorname*{ess\,sup}_{t\in(0,T)}
	\|v(t)\|_X,
	&p=\infty.
\end{cases}
\]

The spaces $H(\operatorname{div};D)$ and $H(\operatorname{rot};D)$ are defined by
\[
H(\operatorname{div};D)
:=
\left\{
\boldsymbol{v}\in[L^2(D)]^2:
\operatorname{div}\boldsymbol{v}\in L^2(D)
\right\},
\]
and
\[
H(\operatorname{rot};D)
:=
\left\{
\boldsymbol{v}\in[L^2(D)]^2:
\operatorname{rot}\boldsymbol{v}\in L^2(D)
\right\},
\]
where
\[
\operatorname{div}\boldsymbol{v}
:=\partial_1v_1+\partial_2v_2,
\quad
\operatorname{rot}\boldsymbol{v}
:=\partial_1v_2-\partial_2v_1,
\]
are understood in the distributional sense. They are Hilbert spaces equipped with the norms
\[
\|\boldsymbol{v}\|_{H(\operatorname{div};D)}
:=
\left(
\|\boldsymbol{v}\|_D^2+
\|\operatorname{div}\boldsymbol{v}\|_D^2
\right)^{1/2},
\]
and
\[
\|\boldsymbol{v}\|_{H(\operatorname{rot};D)}
:=
\left(
\|\boldsymbol{v}\|_D^2+
\|\operatorname{rot}\boldsymbol{v}\|_D^2
\right)^{1/2},
\]
respectively, and $D$ is replaced by $\Omega$ for the global spaces. Finally, $C$ denotes a positive constant, possibly different at each occurrence, that is independent of the discretization parameters.
\subsection{Notation and preliminaries for mixed virtual elements}\label{2.2}
Let $\{\mathcal{T}_h\}_h$ be a sequence of partitions of $\Omega$ into
arbitrary polygons $K$, and let $h$ be the spatial mesh parameter defined
by $h:=\max_{K\in\mathcal{T}_h}h_K$, where $h_K:=\operatorname{diam}(K)$.
We write $\mathcal{E}_h$ for the collection of all edges appearing in the
partition $\mathcal{T}_h$. This set is split into the interior interfaces
$\mathcal{E}_h^{i}$ and the boundary edges $\mathcal{E}_h^{b}$, so that
$\mathcal{E}_h=\mathcal{E}_h^{i}\cup\mathcal{E}_h^{b}$. For each mesh
element $K\in\mathcal{T}_h$, the symbol
$\mathcal{E}_K:=\{E\in\mathcal{E}_h:E\subset\partial K\}$ stands for the
edges that make up $\partial K$.
As is customary in the analysis of virtual element methods, the family
$\{\mathcal{T}_h\}_h$ is required to satisfy the following regularity
conditions: there exists a constant $\rho\in(0,1)$, independent of $h$,
such that

$\bullet$ every edge $E$ of an element $K$ obeys $h_E\ge\rho h_K$;

$\bullet$ every element $K$ is star-shaped with respect to some disc whose radius is at least $\rho h_K$;

$\bullet$ the partitions are quasi-uniform, meaning that $h_K\ge\rho h$ for
all $K\in\mathcal{T}_h$.

For a scalar function $v$ defined on $\Omega$ whose restriction to every
element is smooth, let $v|_{K}$ denote the trace of $v$ on $\partial K$
taken from within $K$. On an interior edge, these one-sided traces need
not coincide. Given $E\in\mathcal{E}_h^{i}$ shared by the elements $K_1$
and $K_2$, the orientation of $E$ is fixed by the unit vector
$\boldsymbol{n}_E$ pointing from $K_1$ into $K_2$, so that
\[
\boldsymbol{n}_E=\boldsymbol{n}_{K_1E}=-\boldsymbol{n}_{K_2E},
\]
where $\boldsymbol{n}_{K_iE}$ is the unit outward normal to $K_i$
restricted to $E$, $i=1,2$. With this convention, the average and the jump
of $v$ across $E$ are given by
\[
\{v\}:=\frac12\bigl(v|_{K_1}+v|_{K_2}\bigr),\qquad
[v]:=v|_{K_1}-v|_{K_2}.
\]
respectively. When $E$ lies on the boundary, i.e., $E\in\mathcal{E}_h^{b}$, the normal
vector $\boldsymbol{n}_E$ is taken to be the unit outward normal to
$\partial\Omega$. By convention, the definitions of the jump and the average
are extended to boundary edges $E$ that belong to the boundary $\partial\Omega$ by setting
\[
\{v\}=[v]=v|_{K},
\]
where \(K\) is the unique element adjacent to \(E\) (i.e., \(E\subset\partial K\)).

For an integer $k\ge 0$, the local virtual element space on each element
$K$ is defined as \cite{BdV2016}
\begin{align*}
\bm{V}_h^{k}(K):=\Bigl\{\boldsymbol{v}_h\in H(\mathrm{div};K)\cap
H(\mathrm{rot};K)\;:\;\boldsymbol{v}_h|_{E}\cdot\boldsymbol{n}_{KE}\in
\mathbb{P}_{k}(E),~\forall E\in\mathcal{E}_K,\notag\\
\mathrm{div}\,\boldsymbol{v}_h\in\mathbb{P}_{k}(K),~ 
\mathrm{rot}\,\boldsymbol{v}_h\in\mathbb{P}_{k-1}(K)\Bigr\}.
\end{align*}
We endow $V_h^{k}(K)$ with the following linear functionals as degrees of
freedom:
\begin{enumerate}
	\item[(i)] for every edge $E$ of $\partial K$ and every
	$q_{k}\in\mathbb{P}_{k}(E)$, the normal moments
	\[
	\boldsymbol{v}_h\longmapsto
	\int_{E}\boldsymbol{v}_h\cdot\boldsymbol{n}_{KE}\,q_{k}\,\mathrm{d}s;
	\]
	\item[(ii)] for every
	$\boldsymbol{g}_{k-1}\in\nabla\mathbb{P}_{k}(K)$, the moments
	\[
	\boldsymbol{v}_h\longmapsto
	\int_{K}\boldsymbol{v}_h\cdot\boldsymbol{g}_{k-1}\,\mathrm{d}\boldsymbol{x};
	\]
	\item[(iii)] for every
	$\boldsymbol{g}_{k}^{\perp}\in(\mathbb{P}_{k}(K))^{2}$ that is
	$L^{2}(K)$-orthogonal to $\nabla\mathbb{P}_{k+1}(K)$, i.e.,
	$(\boldsymbol{g}_{k}^{\perp},\nabla q)_{K}=0$ for all
	$q\in\mathbb{P}_{k+1}(K)$, the moments
	\[
	\boldsymbol{v}_h\longmapsto
	\int_{K}\boldsymbol{v}_h\cdot\boldsymbol{g}_{k}^{\perp}\,\mathrm{d}\boldsymbol{x}.
	\]
\end{enumerate}
In the above definition, $\mathbb{P}_{k}(K)$ stands for the space of
polynomials of total degree at most $k$ on the element $K$, whereas $\mathbb{P}_{k}(E)$ denotes the space
of univariate polynomials of degree at most $k$ on the edge
$E\in\mathcal{E}_K$. We adopt the convention
$\mathbb{P}_{-1}(K)=\{0\}$. 

The associated global discrete space is then given by
\begin{align*}
\bm{V}_h^{k}:=\bigl\{\boldsymbol{v}_h\in H(\mathrm{div};\Omega)\;:\;
\boldsymbol{v}_h|_{K}\in \bm{V}_h^{k}(K),~\forall K\in\mathcal{T}_h\bigr\}.
\end{align*}
In addition, we introduce the following discontinuous finite element space
$Q_h^{k}$:
\[
Q_h^{k}:=\bigl\{q_h\in L^{2}(\Omega)\;:\;q_h|_{K}\in\mathbb{P}_{k}(K),~\forall K\in\mathcal{T}_h\bigr\}.
\]

For every $\bm{v}\in (L^{2}(K))^2$, the local $L^{2}$-orthogonal projection
$\bm{\Pi}_{K}^{0,k}\bm{v}\in(\mathbb{P}_{k}(K))^2$ is defined by
\[
\bigl(\mathbf{\Pi}_{K}^{0,k}\bm{v}-\bm{v},\,\bm{q}\bigr)_{K}=0,\quad \forall \bm{q}\in(\mathbb{P}_{k}(K))^2,
\]
that is, $\bm{\Pi}_{K}^{0,k}$ is the orthogonal projector from $(L^{2}(K))^2$ onto
$(\mathbb{P}_{k}(K))^2$ with respect to the inner product
$(\cdot,\cdot)_{K}$, and it is uniquely determined by the above conditions.

The discrete gradient operator $\bm{\mathcal{G}}_h:Q_h^{k}\to \bm{V}_h^{k}$ is
defined as follows: for every $q_h\in Q_h^{k}$, $\bm{\mathcal{G}}_h q_h\in
\bm{V}_h^{k}$ is the unique element satisfying
\begin{align*}
a_{h}(\bm{\mathcal{G}}_h q_h,\boldsymbol{v}_h\bigr)
=-\bigl(q_h,\mathrm{div}\,\boldsymbol{v}_h\bigr),
\quad\forall \boldsymbol{v}_h\in \bm{V}_h^{k},
\end{align*}
where the global form $a_{h}(\cdot,\cdot):\bm{V}_{h}^{k}\times \bm{V}_{h}^{k}\to\mathbb{C}$ is
assembled element by element as
\[
a_{h}(\bm{u}_{h},\bm{v}_{h})=\sum_{K\in\mathcal{T}_{h}}a_{K}(\bm{u}_{h},\bm{v}_{h}),
\quad\forall \bm{u}_{h},\bm{v}_{h}\in \bm{V}_{h}^{k},
\]
and the local form
$a_{K}(\cdot,\cdot):\bm{V}_{h}^{k}(K)\times \bm{V}_{h}^{k}(K)\to\mathbb{C}$ is given by
\[
a_{K}(\bm{u}_{K},\bm{v}_{K})
=\bigl(\bm{\Pi}_{K}^{0,k}\bm{u}_{K},\bm{\Pi}_{K}^{0,k}\bm{v}_{K}\bigr)_{K}
+|K|\sum_{i=1}^{N_{K}}\phi_{i}\bigl(\bm{u}_{K}-\bm{\Pi}_{K}^{0,k}\bm{u}_{K}\bigr)\,
\overline{\phi_{i}\bigl(\bm{v}_{K}-\bm{\Pi}_{K}^{0,k}\bm{v}_{K}\bigr)},
\]
for all $\bm{u}_{K},\bm{v}_{K}\in \bm{V}_{h}^{k}(K)$, where $N_{K}$ stands for the number of degrees of freedom of $\bm{V}_{h}^{k}(K)$ on $K$ and
$\{\phi_{i}\}_{i=1}^{N_{K}}$ denotes the corresponding set of degrees of
freedom. In addition, $a_{h}$ is coercive and bounded on $\bm{V}_{h}^{k}$ uniformly in
$h$, namely, there exist constants $\alpha_{*},\alpha^{*}>0$, independent
of $h$, such that for every $\bm{v}_{h}\in \bm{V}_{h}^{k}$,
\[
\alpha_{*}\|\bm{v}_{h}\|^{2}\le a_{h}(\bm{v}_{h},\bm{v}_{h})=:\|\bm{v}_{h}\|_{a_h}^2
\le\alpha^{*}\|\bm{v}_{h}\|^{2}.
\]
\subsection{The fully discrete mixed virtual element method}\label{2.3}
Let $0=t_{0}<t_{1}<\cdots<t_{N}=T$ be a uniform partition of $[0,T]$ into
$N$ subintervals of length $\tau:=T/N$. For a sequence
$\{u^{n}\}_{n=0}^{N}$ attached to this grid, where $u^{n}$ stands for the
value of $u$ at the discrete time $t_{n}$, we define the following
difference operators:
\[
D_{\tau}u^{1}=\frac{u^{1}-u^{0}}{\tau},
\quad
D_{\tau}u^{n}=\frac{u^{n}-u^{n-2}}{2\tau},
\quad 2\le n\le N,
\]
together with the averaged quantities
\[
\hat u^{1}=\frac{u^{1}+u^{0}}{2},
\quad
\hat u^{n}=\frac{u^{n}+u^{n-2}}{2},
\quad 2\le n\le N.
\]

With these preparations at hand, we are now in a position to state the
fully discrete virtual element algorithm, which reads as follows: for
$n\ge1$, find $u_{h}^{n}\in Q_{h}^{k}$ such that
\begin{equation}\label{eq:scheme}
	\begin{cases}
		\text{i}\bigl(D_{\tau}u_{h}^{n},v_{h}\bigr)
		-a_h\bigl(\bm{\mathcal{G}}_{h}\hat u_{h}^{n},\,\bm{\mathcal{G}}_{h}v_{h}\bigr)
		+\bigl(\lambda|u_{h}^{n-1}|^{2}\hat u_{h}^{n},\,v_{h}\bigr)=0,
		& n\ge 2,\\[4pt]
	\text{i}\bigl(D_{\tau}u_{h}^{1},v_{h}\bigr)
		-a_h\bigl(\bm{\mathcal{G}}_{h}\hat u_{h}^{1},\,\bm{\mathcal{G}}_{h}v_{h}\bigr)
		+\bigl(\lambda|u^{\frac12}|^{2}\hat u_{h}^{1},\,v_{h}\bigr)=0,
		& n=1,
	\end{cases}
	\qquad\forall v_{h}\in Q_{h}^{k},
\end{equation}
where
\[
u^{\frac12}:=u_{0}(\boldsymbol{x})+\frac{\tau}{2}\,u_{t}(\boldsymbol{x},0),\quad u_h^0 = R_hu^0.\]
Here, the Ritz projection $R_{h}u\in Q_{h}^{k}$ of $u$ is defined by
\begin{equation}\label{eq:ritz}
	a_{h}\bigl(\bm{\mathcal{G}}_{h}(R_{h}u),\bm{\mathcal{G}}_{h}q_h\bigr)
	=-\bigl(\Delta u,q_h\bigr),
	\quad\forall q_{h}\in Q_{h}^{k}.
\end{equation}
By the same argument as in \cite{BdV2016}, the Ritz projection satisfies the
following error estimate:
\begin{equation}\label{eq:ritz-error}
	\|R_{h}u- u\|\le Ch^{k+1}\|u\|_{k+1},
	\quad\forall u\in H_{0}^{1}(\Omega)\cap H^{k+1}(\Omega).
\end{equation}

Clearly, the fully discrete scheme above is designed to mimic the
variational formulation satisfied by the continuous equation. Indeed,
multiplying the equation by $\bar v$ with $v\in H_{0}^{1}(\Omega)$ and
integrating by parts over $\Omega$, we arrive at
\[
\text{i}\bigl(u_t,v\bigr)
-\bigl(\nabla u,\nabla v\bigr)
+\bigl(\lambda|u|^{2}u,v\bigr)=0,
\quad\forall v\in H_{0}^{1}(\Omega),
\]
for almost every $t\in(0,T]$, together with the initial condition
$u(\cdot,0)=u_{0}$. 
\begin{remark}
Setting $\bm{\sigma}_{h}^{n}:=\bm{\mathcal{G}}_{h}u_{h}^{n}$, the scheme
\eqref{eq:scheme} can be recast into the following mixed variational form:
for $n=1,\dots,N$, find $u_{h}^{n}\in Q_{h}^{k}$ and
$\bm{\sigma}_{h}^{n}\in \bm{V}_{h}^{k}$ such that
\begin{equation}\label{eq:mixed-scheme}
\begin{cases}
\text{i}\bigl(D_{\tau}u_{h}^{n},v_{h}\bigr)
	+\bigl(\mathrm{div}\,\hat{\bm{\sigma}}_{h}^{n},v_{h}\bigr)
	+\bigl(\lambda|u_{h}^{n-1}|^{2}\hat u_{h}^{n},v_{h}\bigr)=0,
	&\forall v_{h}\in Q_{h}^{k},\quad n\ge2,\\[4pt]
	i\bigl(D_{\tau}u_{h}^{1},v_{h}\bigr)
	+\bigl(\mathrm{div}\,\hat{\bm{\sigma}}_{h}^{1},v_{h}\bigr)
	+\bigl(\lambda|u^{\frac12}|^{2}\hat u_{h}^{1},v_{h}\bigr)=0,
	&\forall v_{h}\in Q_{h}^{k},\quad n=1,\\[4pt]
	a_{h}\bigl(\hat{\bm{\sigma}}_{h}^{n},\bm{\tau}_{h}\bigr)
	+\bigl(\hat u_{h}^{n},\,\mathrm{div}\,\bm{\tau}_{h}\bigr)=0,
	&\forall \bm{\tau}_{h}\in \bm{V}_{h}^{k},\quad n\ge1,
\end{cases}
\end{equation}
where 
\begin{align*}
\bm{\sigma}_{h}^{0}=\bm{\mathcal{G}}_{h}u_{h}^{0}.
\end{align*}
Clearly, the discrete scheme above mimics the mixed variational
formulation of the continuous problem, which reads: find $u$ and
$\boldsymbol{\sigma}$ such that, for all $v\in L^{2}(\Omega)$ and all
$\boldsymbol{\tau}\in H(\mathrm{div};\Omega)$,
\[
\begin{cases}
	\text{i}\bigl(u_t,v\bigr)
	+\bigl(\mathrm{div}\,\boldsymbol{\sigma},v\bigr)
	+\bigl(\lambda|u|^{2}u,v\bigr)=0,\\[2pt]
	\bigl(\boldsymbol{\sigma},\boldsymbol{\tau}\bigr)
	+\bigl(u,\mathrm{div}\,\boldsymbol{\tau}\bigr)=0,
\end{cases}
\]
together with the initial condition $u(\cdot,0)=u_{0}$.

The use of formulation \eqref{eq:scheme} offers two advantages.
First, it brings out the essential structure of the discrete scheme, for
instance by exhibiting how the discrete gradient $\bm{\mathcal{G}}_{h}$ is
introduced to approximate the continuous gradient $\nabla$. Second, it
renders the subsequent analysis more transparent and technically simpler,
since the mixed form allows the two unknowns $u_{h}^{n}$ and
$\bm{\sigma}_{h}^{n}$ to be treated separately and the corresponding bilinear
forms to be handled with their discrete inf-sup and stability properties.
\end{remark}
\subsection{Some useful tools from discrete functional analysis}\label{2.4}
\begin{lemma}[Discrete Ladyzhenskaya inequality]
	\label{lem:ladyzhenskaya}
	For every $q_{h}\in Q_{h}^{k}$, the following inequality holds:
	\[
	\|q_{h}\|_{0,4}\le C\|q_{h}\|^{1/2}\,\|\bm{\mathcal{G}_h}q_{h}\|^{1/2},
	\]
where $C>0$ is a constant independent of the mesh parameters $h,\tau$ and of the choice of $q_{h}$.
\end{lemma}
\begin{proof}
According to the classical theory of discontinuous finite element methods
\cite{Ern2012}, the following discrete Ladyzhenskaya inequality holds:
\begin{equation}\label{eq:lady}
	\|q_{h}\|_{0,4}\le C\|q_{h}\|_{\mathrm{DG}}^{1/2}\|q_{h}\|^{1/2},
	\quad\forall q_{h}\in Q_{h}^{k},
\end{equation}
where 
\begin{equation*}\label{eq:dg-norm}
	\|q_{h}\|_{\mathrm{DG}}
	:=\biggl(\sum_{K\in\mathcal{T}_{h}}\int_{K}|\nabla q_{h}|^{2}\,\mathrm{d}x
	+\sum_{E\in\mathcal{E}_{h}}\frac{1}{h_{E}}\int_{E}[q_{h}]^{2}\,\mathrm{d}s\biggr)^{1/2}.
\end{equation*}

In view of \eqref{eq:lady}, it remains only to verify that
\begin{equation}\label{eq:dg-grad}
	\|q_{h}\|_{\mathrm{DG}}\le C\|\bm{\mathcal{G}}_{h}q_{h}\|,
	\quad\forall q_{h}\in Q_{h}^{k},
\end{equation}
with a constant $C>0$ independent of $h$, $\tau$ and $q_{h}$. Indeed, once
\eqref{eq:dg-grad} is available, inserting it into \eqref{eq:lady}
immediately yields
\[
\|q_{h}\|_{0,4}\le C\|q_{h}\|^{\frac{1}{2}}\,\|\bm{\mathcal{G}}_{h}q_{h}\|^{\frac{1}{2}},
\]
and this is exactly the desired inequality. Next, we now prove \eqref{eq:dg-grad} in several steps.

\medskip
\noindent
\textbf{Step 1. Construction of local polynomial data.}
For any given $q_h\in Q_h^k$ and each $K\in\mathcal T_h$,
we define a piecewise polynomial function $g_K$ on
$\partial K$ by
\begin{equation}
	g_K|_E
	:=-\frac{1}{h_E}[q_h]
	(\boldsymbol n_E\cdot\boldsymbol n_{KE}),
	\quad \forall E\in\mathcal E_K.
	\label{eq:local-normal-data}
\end{equation}
Clearly, $g_K|_E\in\mathbb P_k(E)$ for every
$E\in\mathcal E_K$. Moreover, for any interior edge
$E=\partial K_1\cap\partial K_2$, we have
\[
g_{K_1}|_E+g_{K_2}|_E=0.
\]

Next, let $f_K\in\mathbb P_k(K)$ be the unique polynomial
determined by
\begin{equation}
   (f_K,p)_K
	=-(\nabla q_h,\nabla p)_K
	+\int_{\partial K}g_K\overline{p}\,\mathrm ds,
	\quad \forall p\in\mathbb P_k(K).
	\label{eq:local-divergence-data}
\end{equation}
Taking $p=1$ in \eqref{eq:local-divergence-data}, we obtain
the compatibility condition
\begin{equation}
	\int_K f_K\,\mathrm d\boldsymbol{x}
	=\int_{\partial K}g_K\,\mathrm ds.
	\label{eq:neumann-compatibility}
\end{equation}

Furthermore, choosing $p=f_K$ in
\eqref{eq:local-divergence-data} and using the
Cauchy--Schwarz inequality, we have
\[
\|f_K\|_K^2
\leq
\|\nabla q_h\|_K\|\nabla f_K\|_K
+\|g_K\|_{\partial K}\|f_K\|_{\partial K}.
\]
It follows from the standard polynomial inverse and
inverse trace inequalities that
\[
\|\nabla f_K\|_K
\leq Ch_K^{-1}\|f_K\|_K,
\quad
\|f_K\|_{\partial K}
\leq Ch_K^{-1/2}\|f_K\|_K.
\]
Consequently,
\begin{equation}
	h_K\|f_K\|_K
	\leq C\left(
	\|\nabla q_h\|_K
	+h_K^{1/2}\|g_K\|_{\partial K}
	\right).
	\label{eq:local-divergence-estimate}
\end{equation}

\medskip
\noindent
\textbf{Step 2. Construction and stability of a local
	virtual element function.}
Consider the following auxiliary Neumann problem on $K$:
\begin{equation}
	\begin{cases}
		\Delta\phi_K=f_K,
		& \text{in } K,\\[2mm]
		\displaystyle
		\frac{\partial\phi_K}{\partial\boldsymbol n_K}
		=g_K,
		& \text{on } \partial K,\\[2mm]
		\displaystyle\int_K\phi_K\,\text{d}\boldsymbol{x}=0.
	\end{cases}
	\label{eq:local-neumann-problem}
\end{equation}
Here, $\boldsymbol n_K$ denotes the unit outward normal
to $\partial K$. In view of the compatibility condition
\eqref{eq:neumann-compatibility}, the above problem
admits a unique weak solution $\phi_K\in H^1(K)$,
which satisfies
\begin{equation}
	(\nabla\phi_K,\nabla w)_K
	=-(f_K,w)_K
	+\int_{\partial K}g_K\overline{w}\,\mathrm ds,
	\quad \forall w\in H^1(K).
	\label{eq:local-neumann-weak}
\end{equation}
We then set
\[
\boldsymbol z_K:=\nabla\phi_K.
\]
By virtue of \eqref{eq:local-neumann-problem}, we have
\[
\operatorname{div}\boldsymbol z_K
=f_K\in\mathbb P_k(K),
\quad
\operatorname{rot}\boldsymbol z_K
=0\in\mathbb P_{k-1}(K),
\]
and
\[
\boldsymbol z_K\cdot\boldsymbol n_{KE}
=g_K|_E\in\mathbb P_k(E),
\quad \forall E\in\mathcal E_K.
\]
Hence, by the definition of the local virtual element
space, we conclude that
\[
\boldsymbol z_K\in\boldsymbol V_h^k(K).
\]

On the other hand, combining
\eqref{eq:local-divergence-data} with
\eqref{eq:local-neumann-weak} yields
\begin{equation}
	(\boldsymbol z_K,\nabla p)_K
	=(\nabla q_h,\nabla p)_K,
	\quad \forall p\in\mathbb P_k(K).
	\label{eq:local-gradient-moments}
\end{equation}
In particular, taking $p=q_h|_K$ gives
\begin{equation}
	(\boldsymbol z_K,\nabla q_h)_K
	=\|\nabla q_h\|_K^2.
	\label{eq:local-gradient-identity}
\end{equation}

We now establish an $L^2$-stability estimate for
$\boldsymbol z_K$. Taking $w=\phi_K$ in
\eqref{eq:local-neumann-weak} and applying the
Cauchy--Schwarz inequality, we obtain
\[
\|\nabla\phi_K\|_K^2
\leq
\|f_K\|_K\|\phi_K\|_K
+\|g_K\|_{\partial K}\|\phi_K\|_{\partial K}.
\]
Since $\phi_K$ has zero mean over $K$, the Poincar\'e
inequality and the scaled trace inequality imply that
\[
\|\phi_K\|_K
\leq Ch_K\|\nabla\phi_K\|_K
\]
and
\[
\begin{aligned}
	\|\phi_K\|_{\partial K}
	&\leq C\left(
	h_K^{-1/2}\|\phi_K\|_K
	+h_K^{1/2}\|\nabla\phi_K\|_K
	\right)\\
	&\leq Ch_K^{1/2}\|\nabla\phi_K\|_K.
\end{aligned}
\]
Therefore,
\[
\|\boldsymbol z_K\|_K
=\|\nabla\phi_K\|_K
\leq C\left(
h_K\|f_K\|_K
+h_K^{1/2}\|g_K\|_{\partial K}
\right).
\]
This, together with
\eqref{eq:local-divergence-estimate}, gives
\begin{equation}
	\|\boldsymbol z_K\|_K
	\leq C\left(
	\|\nabla q_h\|_K
	+h_K^{1/2}\|g_K\|_{\partial K}
	\right).
	\label{eq:local-lifting-estimate}
\end{equation}

Recalling the definition of $g_K$ in
\eqref{eq:local-normal-data} and the mesh regularity
condition $h_E\geq\rho h_K$, we further deduce that
\[
\begin{aligned}
	h_K\|g_K\|_{\partial K}^2
	&=\sum_{E\in\mathcal E_K}
	\frac{h_K}{h_E^2}\|[q_h]\|_E^2\\
	&\leq C\sum_{E\in\mathcal E_K}
	\frac{1}{h_E}\|[q_h]\|_E^2.
\end{aligned}
\]
Inserting this estimate into
\eqref{eq:local-lifting-estimate}, we arrive at
\begin{equation}
	\|\boldsymbol z_K\|_K^2
	\leq C\left(
	\|\nabla q_h\|_K^2
	+\sum_{E\in\mathcal E_K}
	\frac{1}{h_E}\|[q_h]\|_E^2
	\right).
	\label{eq:local-stability}
\end{equation}

\medskip
\noindent
\textbf{Step 3. Construction of a global test function.}
We define a piecewise virtual element function
$\boldsymbol z_h$ by setting
\[
\boldsymbol z_h|_K:=\boldsymbol z_K,
\quad \forall K\in\mathcal T_h.
\]
For every interior edge $E=\partial K_1\cap\partial K_2$,
it follows from \eqref{eq:local-normal-data} that
\[
\begin{aligned}
	\boldsymbol z_h|_{K_1}\cdot\boldsymbol n_{K_1E}
	+\boldsymbol z_h|_{K_2}\cdot\boldsymbol n_{K_2E}
	&=g_{K_1}|_E+g_{K_2}|_E\\
	&=0.
\end{aligned}
\]
Thus, the normal component of $\boldsymbol z_h$
is continuous across all interior edges, which implies
that $\boldsymbol z_h\in H(\operatorname{div};\Omega)$.
Since $\boldsymbol z_h|_K\in\boldsymbol V_h^k(K)$
for every $K\in\mathcal T_h$, we conclude that
\[
\boldsymbol z_h\in\boldsymbol V_h^k.
\]

Moreover, summing \eqref{eq:local-stability} over all
elements and noting that each interior edge is counted
twice, we obtain
\begin{equation}
	\begin{aligned}
		\|\boldsymbol z_h\|^2
		&=\sum_{K\in\mathcal T_h}
		\|\boldsymbol z_K\|_K^2\\
		&\leq C\left(
		\sum_{K\in\mathcal T_h}\|\nabla q_h\|_K^2
		+\sum_{E\in\mathcal E_h}
		\frac{1}{h_E}\|[q_h]\|_E^2
		\right)\\
		&=C\|q_h\|_{\mathrm{DG}}^2.
	\end{aligned}
	\label{eq:global-stability}
\end{equation}

\medskip
\noindent
\textbf{Step 4. Completion of the proof.}
By the definition of the discrete gradient operator
$\bm{\mathcal G_h}$ and elementwise integration by parts,
we have
\[
\begin{aligned}
	a_h(\bm{\mathcal G}_h q_h,\boldsymbol z_h)
	&=-(q_h,\operatorname{div}\boldsymbol z_h)\\
	&=\sum_{K\in\mathcal T_h}
	(\nabla q_h,\boldsymbol z_h)_K
	-\sum_{K\in\mathcal T_h}
	\int_{\partial K}
	q_h\overline{\boldsymbol z_h}\cdot\boldsymbol n_K
	\,\mathrm ds\\
	&=\sum_{K\in\mathcal T_h}
	(\nabla q_h,\boldsymbol z_h)_K
	-\sum_{E\in\mathcal E_h}
	\int_E[q_h]
	\overline{\boldsymbol z_h}\cdot\boldsymbol n_E
	\,\mathrm ds.
\end{aligned}
\]
In view of \eqref{eq:local-normal-data} and
\eqref{eq:local-gradient-identity}, we have
\[
\boldsymbol z_h\cdot\boldsymbol n_E
=-\frac{1}{h_E}[q_h],
\quad \forall E\in\mathcal E_h,
\]
and
\[
(\nabla q_h,\boldsymbol z_h)_K
=\|\nabla q_h\|_K^2,
\quad \forall K\in\mathcal T_h.
\]
Consequently,
\begin{equation}
	\begin{aligned}
		a_h(\bm{\mathcal G}_h q_h,\boldsymbol z_h)
		&=\sum_{K\in\mathcal T_h}\|\nabla q_h\|_K^2
		+\sum_{E\in\mathcal E_h}
		\frac{1}{h_E}\|[q_h]\|_E^2\\
		&=\|q_h\|_{\mathrm{DG}}^2.
	\end{aligned}
	\label{eq:dg-energy-identity}
\end{equation}
Combining the uniform boundedness of $a_h(\cdot,\cdot)$
with \eqref{eq:global-stability} and
\eqref{eq:dg-energy-identity}, we obtain
\[
\begin{aligned}
	\|q_h\|_{\mathrm{DG}}^2
	&=a_h(\bm{\mathcal G}_h q_h,\boldsymbol z_h)\\
	&\leq C\|\bm{\mathcal G}_h q_h\|
	\|\boldsymbol z_h\|\\
	&\leq C\|\bm{\mathcal G}_h q_h\|
	\|q_h\|_{\mathrm{DG}}.
\end{aligned}
\]
If $\|q_h\|_{\mathrm{DG}}=0$, then (2.6) holds
trivially. Otherwise, dividing both sides by
$\|q_h\|_{\mathrm{DG}}$ yields
\[
\|q_h\|_{\mathrm{DG}}
\leq C\|\bm{\mathcal G}_h q_h\|,
\]
where $C$ is independent of $h$, $\tau$ and $q_h$.
This proves (2.6), and hence completes the proof of
the lemma.
\end{proof}

\begin{lemma}[Discrete Sobolev embedding inequality]
	\label{lem:discrete-sobolev}
	For any $1\leq p<\infty$, there exists a positive
	constant $C$, independent of the mesh parameters
	$h$, $\tau$ and the choice of $q_h$, such that
	\begin{equation}
		\|q_h\|_{0,p}
		\leq C\|\bm{\mathcal G}_h q_h\|,
		\quad \forall q_h\in Q_h^k.
		\label{eq:discrete-sobolev}
	\end{equation}
\end{lemma}

\begin{proof}
	According to the discrete Sobolev embedding inequality
	for piecewise polynomial functions \cite{Ern2012},
	we have
	\[
	\|q_h\|_{0,p}
	\leq C\|q_h\|_{\mathrm{DG}},
	\quad \forall q_h\in Q_h^k,
	\quad 1\leq p<\infty.
	\]
	Combining this inequality with (2.6), we immediately obtain
	\[
	\|q_h\|_{0,p}
	\leq C\|q_h\|_{\mathrm{DG}}
	\leq C\|\bm{\mathcal G}_h q_h\|,
	\]
	which completes the proof.
\end{proof}

\begin{lemma}[Inverse inequality]
		\label{lem:inverse-inequality}
		There exists a positive constant $C$, independent of
		$h$, $\tau$ and the choice of $q_h$, such that
		\begin{equation}
			\|\bm{\mathcal G}_h q_h\|
			\leq Ch^{-1}\|q_h\|,
			\quad \forall q_h\in Q_h^k.
		\end{equation}
	\end{lemma}
	
	\begin{proof}
		Since $\operatorname{div}\boldsymbol v_h
		\in\mathbb P_k(K)$ for every
		$\boldsymbol v_h\in \bm{V}_h^k(K)$,
		following the argument of
		\cite[Eq.~(30)]{BeiraoDaVeiga2022},
		we have the local inverse inequality
		\[
		\|\operatorname{div}\boldsymbol v_h\|_K
		\leq Ch_K^{-1}\|\boldsymbol v_h\|_K,
		\quad
		\forall\boldsymbol v_h\in \bm{V}_h^k(K).
		\]
		Summing the squares of the above inequality over
		all elements and invoking the quasi-uniformity
		of the mesh, we obtain
		\[
		\|\operatorname{div}\boldsymbol v_h\|
		\leq Ch^{-1}\|\boldsymbol v_h\|,
		\quad
		\forall\boldsymbol v_h\in \bm{V}_h^k.
		\]
		By the definition of the discrete gradient operator
		$\bm{\mathcal G}_h$ and the uniform coercivity of
		$a_h(\cdot,\cdot)$, we deduce that
		\[
		\begin{aligned}
			\alpha_*\|\bm{\mathcal G}_h q_h\|^2
			&\leq a_h(\bm{\mathcal G}_h q_h,\bm{\mathcal G}_h q_h)\\
			&=-(q_h,\operatorname{div}\bm{\mathcal G}_h q_h)\\
			&\leq \|q_h\|
			\|\operatorname{div}\bm{\mathcal G}_h q_h\|\\
			&\leq Ch^{-1}\|q_h\|\|\bm{\mathcal G}_h q_h\|.
		\end{aligned}
		\]
		Consequently,
		\[
		\|\bm{\mathcal G}_h q_h\|
		\leq Ch^{-1}\|q_h\|,
		\]
		which completes the proof.
\end{proof}
\begin{lemma}[Transfer inequality \cite{Zhao2025}]
	\label{lem:discrete-sequence}
	Let $(V,\|\cdot\|)$ be a normed linear space and
	let $\{v^n\}_{n=0}^{N}\subset V$ be an arbitrary
	sequence. Then, for any $1\leq n\leq N$, we have
	\begin{equation}
		\|v^n\|
		\leq 2\sum_{k=1}^{n}\|\hat v^k\|+\|v^0\|.
		\label{eq:discrete-sequence}
	\end{equation}
\end{lemma}
\section{Numerical analysis of the fully discrete numerical scheme}
\subsection{Conservation properties and boundedness of the numerical solution}
In this section, we investigate the discrete mass
and energy conservation properties of the fully discrete
mixed virtual element scheme (2.1).
\begin{theorem}[Discrete conservation laws]
	\label{thm:conservation}
	Let $\{u_h^n\}_{n=0}^{N}$ be the numerical solution
	generated by the fully discrete mixed virtual element
	scheme (2.1). Then the following discrete conservation
	laws hold:
	\begin{equation}
		M_h^n=M_h^0,\quad 1\leq n\leq N,
		\label{eq:mass-conservation}
	\end{equation}
	and
	\begin{equation}
		E_h^n=E_h^1,\quad 2\leq n\leq N,
		\label{eq:energy-conservation}
	\end{equation}
	where the discrete mass and energy are respectively
	defined by
	\[
	M_h^n:=\|u_h^n\|^2,
	\]
	and
	\[
	E_h^n:=
	\frac{1}{2}\left(
	\|\bm{\mathcal G}_h u_h^n\|_{a_h}^2
	+\|\bm{\mathcal G}_h u_h^{n-1}\|_{a_h}^2
	\right)
	-\frac{\lambda}{2}
	\int_\Omega
	|u_h^n|^2|u_h^{n-1}|^2\,\text{d}\boldsymbol{x}.
	\]
\end{theorem}

\begin{proof}
	The proof is divided into two steps.
	
	\medskip
	\noindent
	\textbf{Step 1. Mass conservation.}
	Taking $v_h=\hat u_h^n$ in (2.1) for $n\geq 2$
	and taking the imaginary part of the resulting
	identity, we obtain
	\[
	\operatorname{Re}
	(D_\tau u_h^n,\hat u_h^n)=0,
	\]
	since both
	$a_h(\bm{\mathcal G}_h\hat u_h^n,
	\bm{\mathcal G}_h\hat u_h^n)$ and
	$(|u_h^{n-1}|^2\hat u_h^n,\hat u_h^n)$
	are real-valued.
	
	Recalling the definitions of $D_\tau u_h^n$ and
	$\hat u_h^n$, we have
	\[
	\begin{aligned}
		0
		&=\operatorname{Re}
		(D_\tau u_h^n,\hat u_h^n)\\
		&=\frac{1}{4\tau}
		\operatorname{Re}
		(u_h^n-u_h^{n-2},u_h^n+u_h^{n-2})\\
		&=\frac{1}{4\tau}
		\left(
		\|u_h^n\|^2-\|u_h^{n-2}\|^2
		\right).
	\end{aligned}
	\]
	Consequently,
	\begin{equation}
		\|u_h^n\|^2=\|u_h^{n-2}\|^2,
		\quad 2\leq n\leq N.
		\label{eq:mass-recursion}
	\end{equation}
	
	Similarly, choosing $v_h=\hat u_h^1$ in the
	first-step scheme of (2.1) and taking the imaginary
	part, we arrive at
	\[
	0=\operatorname{Re}
	(D_\tau u_h^1,\hat u_h^1)
	=\frac{1}{2\tau}
	\left(
	\|u_h^1\|^2-\|u_h^0\|^2
	\right),
	\]
	which implies that
	\[
	\|u_h^1\|^2=\|u_h^0\|^2.
	\]
	Combining this identity with
	\eqref{eq:mass-recursion} and proceeding recursively
	along the even and odd time levels, we conclude that
	\[
	M_h^n=\|u_h^n\|^2
	=\|u_h^0\|^2=M_h^0,
	\qquad 0\leq n\leq N.
	\]
	This proves the discrete mass conservation law
	\eqref{eq:mass-conservation}.
	
	\medskip
	\noindent
	\textbf{Step 2. Energy conservation.}
	Taking $v_h=D_\tau u_h^n$ in (2.1) for $n\geq 2$
	and taking the real part of the resulting identity
	yield
	\begin{equation}
		\operatorname{Re}
		a_h(\bm{\mathcal G}_h\hat u_h^n,
		\bm{\mathcal G}_h D_\tau u_h^n)
		-\lambda\operatorname{Re}
		(|u_h^{n-1}|^2\hat u_h^n,D_\tau u_h^n)
		=0,
		\label{eq:energy-identity}
	\end{equation}
	where we have used the fact that
	$\operatorname{Re}
	(\mathrm i D_\tau u_h^n,D_\tau u_h^n)=0$.
	
	By the linearity of $\bm{\mathcal G_h}$ and the Hermitian
	symmetry of $a_h(\cdot,\cdot)$, we deduce that
	\[
	\begin{aligned}
		&\operatorname{Re}
		a_h(\bm{\mathcal G}_h\hat u_h^n,
		\bm{\mathcal G}_h D_\tau u_h^n)\\
		&\quad=
		\frac{1}{4\tau}
		\operatorname{Re}
		a_h\left(
		\bm{\mathcal G}_h(u_h^n+u_h^{n-2}),
		\bm{\mathcal G}_h(u_h^n-u_h^{n-2})
		\right)\\
		&\quad=
		\frac{1}{4\tau}
		\left(
		\|\bm{\mathcal G}_h u_h^n\|_{a_h}^2
		-\|\bm{\mathcal G}_h u_h^{n-2}\|_{a_h}^2
		\right).
	\end{aligned}
	\]
	On the other hand, a straightforward calculation
	gives
	\[
	\begin{aligned}
		&\operatorname{Re}
		(|u_h^{n-1}|^2\hat u_h^n,D_\tau u_h^n)\\
		&\quad=
		\frac{1}{4\tau}
		\operatorname{Re}
		\int_\Omega
		|u_h^{n-1}|^2
		(u_h^n+u_h^{n-2})
		\overline{(u_h^n-u_h^{n-2})}\,\mathrm d\boldsymbol{x}\\
		&\quad=
		\frac{1}{4\tau}
		\int_\Omega |u_h^{n-1}|^2
		\left(
		|u_h^n|^2-|u_h^{n-2}|^2
		\right)\,\mathrm d\boldsymbol{x}.
	\end{aligned}
	\]
	Substituting the above two identities into
	\eqref{eq:energy-identity} leads to
	\[
	\begin{aligned}
		&\|\bm{\mathcal G}_h u_h^n\|_{a_h}^2
		-\|\bm{\mathcal G}_h u_h^{n-2}\|_{a_h}^2\\
		&\quad-
		\lambda\int_\Omega |u_h^{n-1}|^2
		\left(
		|u_h^n|^2-|u_h^{n-2}|^2
		\right)\,\mathrm d\boldsymbol{x}=0.
	\end{aligned}
	\]
	In view of the definition of $E_h^n$, the above
	identity can be equivalently rewritten as
	\[
	E_h^n-E_h^{n-1}=0,
	\quad 2\leq n\leq N.
	\]
	A recursive argument then yields
	\[
	E_h^n=E_h^1,\quad 2\leq n\leq N.
	\]
	This establishes the discrete energy conservation
	law \eqref{eq:energy-conservation} and completes
	the proof of the theorem.
\end{proof}
\subsection{Convergence analysis of the mixed virtual element method}
In this subsection, we establish an optimal error
estimate for the fully discrete mixed virtual element
scheme without imposing any coupling condition
between the temporal and spatial discretization
parameters. Throughout the analysis, we assume
that $k\geq 1$ and that the exact solution satisfies
the regularity condition
\[
\begin{aligned}
	u\in {}&
	W^{3,\infty}(0,T;L^2(\Omega))
	\cap W^{2,\infty}(0,T;H^2(\Omega))
	\cap W^{1,\infty}(0,T;H^{k+1}(\Omega)).
\end{aligned}
\]

For notational convenience, we set
\[
\xi^n:=u^n-R_hu^n,\quad
\eta^n:=R_hu^n-u_h^n,
\quad 0\leq n\leq N.
\]
Consequently, the total error admits the decomposition
\[
u^n-u_h^n=\xi^n+\eta^n.
\]
In what follows, we use the abbreviation
\[
\mathcal E:=h^{k+1}+\tau^2.
\]

It follows from the approximation property of the
Ritz projection that
\begin{equation}
	\max_{0\leq n\leq N}\|\xi^n\|
	\leq Ch^{k+1}.
	\label{eq:projection-error}
\end{equation}

Let $P_h$ be the $L^2$-orthogonal projection onto
$Q_h^k$. By the standard polynomial inverse inequality
and the approximation properties of $R_h$ and $P_h$,
we have
\[
\begin{aligned}
	\|R_hu^n\|_{0,\infty}
	&\leq \|P_hu^n\|_{0,\infty}
	+\|R_hu^n-P_hu^n\|_{0,\infty}\\
	&\leq C\|u^n\|_{0,\infty}
	+Ch^{-1}\|R_hu^n-P_hu^n\|\\
	&\leq C(1+h^k)
	\leq C.
\end{aligned}
\]
Moreover, recalling the definition of $R_h$, we obtain
\[
\begin{aligned}
	\|\bm{\mathcal G}_hR_hu^n\|_{a_h}^2
	&=-(\Delta u^n,R_hu^n)\\
	&\leq \|\Delta u^n\|\|R_hu^n\|
	\leq C.
\end{aligned}
\]
Hence, the uniform coercivity of $a_h(\cdot,\cdot)$
implies that
\begin{equation}
	\max_{0\leq n\leq N}
	\left(
	\|R_hu^n\|_{0,\infty}
	+\|\bm{\mathcal G}_hR_hu^n\|
	\right)
	\leq C.
	\label{eq:projection-boundedness}
\end{equation}

To quantify the consistency error of the time
discretization, we introduce
\[
s_n:=
\begin{cases}
	t_{1/2}, & n=1,\\
	t_{n-1}, & 2\leq n\leq N,
\end{cases}
\]
and
\[
b^n:=
\begin{cases}
	u^0+\dfrac{\tau}{2}u_t(0), & n=1,\\[2mm]
	u^{n-1}, & 2\leq n\leq N.
\end{cases}
\]
Define the consistency residual by
\[
\begin{aligned}
	\mathcal R^n:={}&
	\mathrm i(D_\tau R_hu^n-u_t(s_n))\\
	&+\Delta(\hat u^n-u(s_n))\\
	&+\lambda\left(
	|b^n|^2R_h\hat u^n
	-|u(s_n)|^2u(s_n)
	\right).
\end{aligned}
\]

Under the prescribed regularity assumptions,
Taylor's formula gives
\[
\|D_\tau u^n-u_t(s_n)\|
+\|\hat u^n-u(s_n)\|_2
\leq C\tau^2,
\quad 1\leq n\leq N,
\]
and
\[
\|b^n-u(s_n)\|\leq C\tau^2.
\]
In addition, the approximation property of $R_h$
and the regularity of $u_t$ imply that
\[
\|D_\tau(R_hu^n-u^n)\|
\leq Ch^{k+1}.
\]
Since $u$, $b^n$ and $R_hu^n$ are uniformly bounded
in the $L^\infty$-norm, combining the preceding
estimates yields
\begin{equation}
	\|\mathcal R^n\|
	\leq C(h^{k+1}+\tau^2)
	=C\mathcal E,
	\quad 1\leq n\leq N.
	\label{eq:consistency-error}
\end{equation}

\begin{lemma}
	\label{lem:initial-error}
	Let $u^1$ be the exact solution at $t=t_1$, and
	let $u_h^1$ be the numerical approximation obtained
	from the starting scheme in (2.1). Then the following
	estimate holds:
	\begin{equation}
		\|\eta^1\|
		+\tau\|\bm{\mathcal G}_h\eta^1\|
		\leq C(h^{k+1}+\tau^2),
		\label{eq:initial-error}
	\end{equation}
	where $C$ is independent of $h$ and $\tau$.
\end{lemma}

\begin{proof}
	Combining the starting scheme in (2.1) with the
	definition of the Ritz projection, we derive
	the error equation
	\begin{equation}
		\begin{aligned}
			&\mathrm i(D_\tau\eta^1,v_h)
			-a_h(\bm{\mathcal G}_h\hat\eta^1,
			\bm{\mathcal G}_hv_h)\\
			&\quad
			+\lambda(|b^1|^2\hat\eta^1,v_h)
			=(\mathcal R^1,v_h),
			\quad \forall v_h\in Q_h^k.
		\end{aligned}
		\label{eq:initial-error-equation}
	\end{equation}
	
	Since the initial approximation is prescribed by
	$u_h^0=R_hu^0$, it follows that $\eta^0=0$.
	Consequently,
	\[
	D_\tau\eta^1=\frac{\eta^1}{\tau},
	\quad
	\hat\eta^1=\frac{\eta^1}{2}.
	\]
	With the choice $v_h=\eta^1$ in
	\eqref{eq:initial-error-equation}, we obtain
	\[
	\frac{\mathrm i}{\tau}\|\eta^1\|^2
	-\frac12\|\bm{\mathcal G}_h\eta^1\|_{a_h}^2
	+\frac{\lambda}{2}
	\||b^1|\eta^1\|^2
	=(\mathcal R^1,\eta^1).
	\]
	
	Extracting the imaginary part and invoking
	\eqref{eq:consistency-error}, we have
	\[
	\frac1\tau\|\eta^1\|^2
	=\operatorname{Im}(\mathcal R^1,\eta^1)
	\leq C\mathcal E\|\eta^1\|.
	\]
	This immediately leads to
	\begin{equation}
		\|\eta^1\|\leq C\tau\mathcal E.
		\label{eq:initial-l2-error}
	\end{equation}
	
	On the other hand, the real part of the same
	identity gives
	\[
	\begin{aligned}
		\frac12\|\bm{\mathcal G}_h\eta^1\|_{a_h}^2
		&=
		\frac{\lambda}{2}\||b^1|\eta^1\|^2
		-\operatorname{Re}(\mathcal R^1,\eta^1)\\
		&\leq
		C\|\eta^1\|^2
		+C\mathcal E\|\eta^1\|.
	\end{aligned}
	\]
	Substituting \eqref{eq:initial-l2-error} into
	the above estimate and noting that $\tau\leq T$,
	we deduce that
	\[
	\begin{aligned}
		\|\bm{\mathcal G}_h\eta^1\|_{a_h}^2
		&\leq C(\tau^2+\tau)\mathcal E^2\\
		&\leq C\tau\mathcal E^2.
	\end{aligned}
	\]
	The uniform coercivity of $a_h(\cdot,\cdot)$
	therefore yields
	\begin{equation}
		\|\bm{\mathcal G}_h\eta^1\|
		\leq C\tau^{1/2}\mathcal E.
		\label{eq:initial-gradient-error}
	\end{equation}
	
	Finally, combining \eqref{eq:initial-l2-error}
	and \eqref{eq:initial-gradient-error}, we conclude
	that
	\[
	\|\eta^1\|
	+\tau\|\bm{\mathcal G}_h\eta^1\|
	\leq C(\tau+\tau^{3/2})\mathcal E
	\leq C\mathcal E.
	\]
	The proof is complete.
	\end{proof}
	\begin{lemma}
		\label{lem:global-discrete-error}
		Let $u^n$ and $u_h^n$ denote the exact and numerical
		solutions at $t=t_n$, respectively. For $k\geq 1$,
		there exists a positive constant $C$, independent
		of $h$ and $\tau$, such that
		\begin{equation}
			\|\eta^n\|
			+\tau\|\bm{\mathcal G}_h\eta^n\|
			\leq C(h^{k+1}+\tau^2),
			\quad 0\leq n\leq N.
			\label{eq:global-discrete-error}
		\end{equation}
	\end{lemma}
	
	\begin{proof}
		We carry out the analysis in the following five steps.
		
		\medskip
		\noindent
		\textbf{Step 1. Formulation of the error equation.}
		
		For $2\leq n\leq N$, subtracting the numerical
		scheme (2.1) from the corresponding relation
		satisfied by the projected exact solution gives
		\begin{equation}
			\begin{aligned}
				&\mathrm i(D_\tau\eta^n,v_h)
				-a_h(\bm{\mathcal G}_h\hat\eta^n,
				\bm{\mathcal G}_hv_h)\\
				&\quad
				+\lambda(|u_h^{n-1}|^2\hat\eta^n,v_h)
				=(\mathcal F^n,v_h),
				\quad \forall v_h\in Q_h^k,
			\end{aligned}
			\label{eq:general-error-equation}
		\end{equation}
		where
		\[
		\mathcal F^n:=\mathcal R^n-\lambda\mathcal N^n,
		\]
		with
		\[
		\mathcal N^n:=
		(|u^{n-1}|^2-|u_h^{n-1}|^2)R_h\hat u^n.
		\]
		
		\medskip
		\noindent
		\textbf{Step 2. Control of the nonlinear error.}
		
		We first work in the regime in which both
		discretization parameters are sufficiently small.
		The remaining parameter configurations will be
		addressed in Step 5.
		
		The initialization and Lemma~3.1 ensure that
		\[
		\|\bm{\mathcal G}_h\eta^j\|\leq 1,
		\quad j=0,1,
		\]
		when $h$ and $\tau$ are sufficiently small.
		
		Suppose that, for some $2\leq m\leq N$,
		\begin{equation}
			\|\bm{\mathcal G}_h\eta^j\|\leq 1,
			\quad 0\leq j\leq m-1.
			\label{eq:gradient-induction}
		\end{equation}
		
		Since $u_h^{n-1}=R_hu^{n-1}-\eta^{n-1}$,
		the nonlinear residual can be expressed as
		\[
		\begin{aligned}
			\mathcal N^n={}&
			(|u^{n-1}|^2-|R_hu^{n-1}|^2)
			R_h\hat u^n\\
			&+2\operatorname{Re}
			(R_hu^{n-1}\overline{\eta^{n-1}})
			R_h\hat u^n\\
			&-|\eta^{n-1}|^2R_h\widehat u^n.
		\end{aligned}
		\]
		Using the uniform boundedness of the exact
		solution and \eqref{eq:projection-boundedness},
		we obtain
		\[
		\begin{aligned}
			\|\mathcal N^n\|
			&\leq C\big(
			\|\xi^{n-1}\|
			+\|\eta^{n-1}\|
			+\|\eta^{n-1}\|_{0,4}^2
			\big)\\
			&\leq C\big(
			h^{k+1}
			+\|\eta^{n-1}\|
			+\|\eta^{n-1}\|_{0,4}^2
			\big).
		\end{aligned}
		\]
		An application of the discrete Ladyzhenskaya
		inequality established in Lemma~2.1 yields
		\[
		\|\eta^{n-1}\|_{0,4}^2
		\leq C\|\eta^{n-1}\|
		\|\bm{\mathcal G}_h\eta^{n-1}\|.
		\]
		In view of the induction hypothesis
		\eqref{eq:gradient-induction}, we thus have
		\begin{equation}
			\|\mathcal N^n\|
			\leq C(h^{k+1}+\|\eta^{n-1}\|),
			\quad 2\leq n\leq m.
			\label{eq:nonlinear-error-bound}
		\end{equation}
		Consequently, together with
		\eqref{eq:consistency-error}, this implies
		\begin{equation}
			\|\mathcal F^n\|
			\leq C(\mathcal E+\|\eta^{n-1}\|),
			\quad 2\leq n\leq m.
			\label{eq:forcing-error-bound}
		\end{equation}
		
		\medskip
		\noindent
		\textbf{Step 3. Estimates for the discrete error
			and its discrete gradient.}
		
		We first establish an estimate in the $L^2$-norm.
		Testing \eqref{eq:general-error-equation} with
		$v_h=\hat\eta^n$ and taking the imaginary part,
		we arrive at
		\[
		\operatorname{Re}
		(D_\tau\eta^n,\hat\eta^n)
		=
		\operatorname{Im}
		(\mathcal F^n,\hat\eta^n),
		\]
		because the remaining two terms on the left-hand
		side of \eqref{eq:general-error-equation} are real.
		
		By the definition of the time difference operator,
		\[
		\operatorname{Re}
		(D_\tau\eta^n,\hat\eta^n)
		=
		\frac{\|\eta^n\|^2-\|\eta^{n-2}\|^2}{4\tau}.
		\]
		Therefore,
		\[
		\begin{aligned}
			\|\eta^n\|^2-\|\eta^{n-2}\|^2
			&\leq 4\tau\|\mathcal F^n\|
			\|\hat\eta^n\|\\
			&\leq 2\tau\|\mathcal F^n\|
			\left(\|\eta^n\|+\|\eta^{n-2}\|\right).
		\end{aligned}
		\]
		After dividing by
		$\|\eta^n\|+\|\eta^{n-2}\|$, whenever it is nonzero,
		and employing \eqref{eq:forcing-error-bound},
		we obtain
		\begin{equation}
			\|\eta^n\|-\|\eta^{n-2}\|
			\leq C\tau(\mathcal E+\|\eta^{n-1}\|).
			\label{eq:error-recursion}
		\end{equation}
		The above inequality is also valid when the
		denominator vanishes.
		
		Let
		\[
		X_n:=\max_{0\leq j\leq n}\|\eta^j\|.
		\]
		It follows from \eqref{eq:error-recursion} that
		\[
		X_n\leq (1+C\tau)X_{n-1}+C\tau\mathcal E,
		\quad 2\leq n\leq m.
		\]
		Iterating this inequality and taking into account
		Lemma~3.1, we deduce that
		\[
		\begin{aligned}
			X_n
			&\leq (1+C\tau)^{n-1}X_1
			+C\tau\mathcal E
			\sum_{j=0}^{n-2}(1+C\tau)^j\\
			&\leq C\exp(CT)\mathcal E,\quad 2\leq n\leq m.
		\end{aligned}
		\]
		Hence,
		\begin{equation}
			\max_{0\leq n\leq m}\|\eta^n\|
			\leq C\mathcal E.
			\label{eq:global-l2-error}
		\end{equation}
		In particular, \eqref{eq:forcing-error-bound}
		now reduces to
		\begin{equation}
			\|\mathcal F^n\|\leq C\mathcal E,
			\quad 2\leq n\leq m.
			\label{eq:uniform-forcing-error}
		\end{equation}
		
		We next derive an estimate for the discrete
		gradient of $\eta^n$. Choosing
		$v_h=D_\tau\eta^n$ in
		\eqref{eq:general-error-equation} and retaining
		the real part, we obtain
		\[
		\begin{aligned}
			&\operatorname{Re}
			a_h(\bm{\mathcal G}_h\hat\eta^n,
			\bm{\mathcal G}_hD_\tau\eta^n)\\
			&\quad=
			\lambda\operatorname{Re}
			(|u_h^{n-1}|^2\hat\eta^n,
			D_\tau\eta^n)
			-\operatorname{Re}
			(\mathcal F^n,D_\tau\eta^n).
		\end{aligned}
		\]
		The Hermitian symmetry of $a_h(\cdot,\cdot)$
		implies that
		\[
		\begin{aligned}
			&\operatorname{Re}
			a_h(\bm{\mathcal G}_h\widehat\eta^n,
			\bm{\mathcal G}_hD_\tau\eta^n)\\
			&\quad=
			\frac{1}{4\tau}
			\left(
			\|\bm{\mathcal G}_h\eta^n\|_{a_h}^2
			-\|\bm{\mathcal G}_h\eta^{n-2}\|_{a_h}^2
			\right).
		\end{aligned}
		\]
		Accordingly, we have
		\begin{equation}
			\begin{aligned}
				&\|\bm{\mathcal G}_h\eta^n\|_{a_h}^2
				-\|\bm{\mathcal G}_h\eta^{n-2}\|_{a_h}^2\\
				&\quad=
				4\tau\lambda\operatorname{Re}
				(|u_h^{n-1}|^2\hat\eta^n,
				D_\tau\eta^n)
				-4\tau\operatorname{Re}
				(\mathcal F^n,D_\tau\eta^n),\quad 2\leq n\leq m.
			\end{aligned}
			\label{eq:gradient-error-identity}
		\end{equation}
		
		To handle the nonlinear term, we employ the
		discrete Sobolev embedding inequality in
		Lemma~2.2. In fact, recalling
		\eqref{eq:projection-boundedness} and
		\eqref{eq:gradient-induction}, we have
		\[
		\begin{aligned}
			\|u_h^{n-1}\|_{0,6}
			&\leq \|R_hu^{n-1}\|_{0,6}
			+\|\eta^{n-1}\|_{0,6}\\
			&\leq C+C\|\bm{\mathcal G}_h\eta^{n-1}\|\\
			&\leq C.
		\end{aligned}
		\]
		Consequently, H\"older's inequality and Lemma~2.2
		give
		\[
		\begin{aligned}
			\||u_h^{n-1}|^2\hat\eta^n\|
			&\leq
			\|u_h^{n-1}\|_{0,6}^2
			\|\hat\eta^n\|_{0,6}\\
			&\leq C\|\bm{\mathcal G}_h\hat\eta^n\|\\
			&\leq C\left(
			\|\bm{\mathcal G}_h\eta^n\|
			+\|\bm{\mathcal G}_h\eta^{n-2}\|
			\right).
		\end{aligned}
		\]
		Furthermore, it follows from
		\eqref{eq:global-l2-error} that
		\[
		\begin{aligned}
			\|D_\tau\eta^n\|
			&\leq\frac{1}{2\tau}
			\left(\|\eta^n\|+\|\eta^{n-2}\|\right)\\
			&\leq C\tau^{-1}\mathcal E.
		\end{aligned}
		\]
		
		Inserting these estimates and
		\eqref{eq:uniform-forcing-error} into
		\eqref{eq:gradient-error-identity}, and using the
		norm equivalence associated with $a_h$, we obtain
		\begin{equation}
			\begin{aligned}
				&\|\bm{\mathcal G}_h\eta^n\|_{a_h}^2
				-\|\bm{\mathcal G}_h\eta^{n-2}\|_{a_h}^2\\
				&\quad\leq C\mathcal E\left(
				\|\bm{\mathcal G}_h\eta^n\|_{a_h}
				+\|\bm{\mathcal G}_h\eta^{n-2}\|_{a_h}
				+\mathcal E
				\right),\quad 2\leq n\leq m.
			\end{aligned}
			\label{eq:gradient-error-recursion}
		\end{equation}
		
		Introducing
		\[
		Y_m:=\max_{0\leq j\leq m}
		\|\bm{\mathcal G}_h\eta^j\|_{a_h},
		\]
		and summing \eqref{eq:gradient-error-recursion}
		along the even and odd time indices separately,
		we deduce from Lemma~3.1 and $\eta^0=0$ that
		\[
		\begin{aligned}
			Y_m^2
			&\leq C\mathcal E^2
			+Cm\mathcal E(Y_m+\mathcal E)\\
			&\leq C\mathcal E^2
			+C\tau^{-1}\mathcal E(Y_m+\mathcal E),
		\end{aligned}
		\]
		where $m\tau\leq T$ has been used.
		
		Multiplying the above inequality by $\tau^2$
		and applying Young's inequality, we arrive at
		\[
		\begin{aligned}
			\tau^2Y_m^2
			&\leq C\mathcal E^2
			+C\mathcal E(\tau Y_m)\\
			&\leq \frac12\tau^2Y_m^2
			+C\mathcal E^2.
		\end{aligned}
		\]
		Thus,
		\begin{equation}
			\tau\max_{0\leq n\leq m}
			\|\bm{\mathcal G}_h\eta^n\|
			\leq C\mathcal E.
			\label{eq:weighted-gradient-error}
		\end{equation}
		
		Combining \eqref{eq:global-l2-error} with
		\eqref{eq:weighted-gradient-error}, we conclude
		that
		\begin{equation}
			\|\eta^n\|
			+\tau\|\bm{\mathcal G}_h\eta^n\|
			\leq C\mathcal E,
			\quad 0\leq n\leq m,
			\label{eq:combined-error-induction}
		\end{equation}
		under the induction hypothesis
		\eqref{eq:gradient-induction}.
		
		\medskip
		\noindent
		\textbf{Step 4. Verification of the induction
			hypothesis at the current time level.}
		
		It remains to show that the discrete gradient
		of $\eta^m$ satisfies the same bound as those
		at the preceding time levels.
		
		If $\tau\leq h$, the inverse inequality in
		Lemma~2.3, together with
		\eqref{eq:global-l2-error}, implies that
		\[
		\begin{aligned}
			\|\bm{\mathcal G}_h\eta^m\|
			&\leq Ch^{-1}\|\eta^m\|\\
			&\leq Ch^{-1}(h^{k+1}+\tau^2)\\
			&\leq C(h^k+h).
		\end{aligned}
		\]
		
		If $\tau>h$, we infer from
		\eqref{eq:weighted-gradient-error} that
		\[
		\begin{aligned}
			\|\bm{\mathcal G}_h\eta^m\|
			&\leq C\tau^{-1}(h^{k+1}+\tau^2)\\
			&\leq C(h^k+\tau).
		\end{aligned}
		\]
		
		Since $k\geq 1$, both upper bounds tend to zero
		as $h$ and $\tau$ tend to zero independently.
		We may therefore choose a fixed positive
		constant $\delta$, independent of the
		discretization parameters, such that whenever
		$h+\tau\leq\delta$, the preceding estimates yield
		\[
		\|\bm{\mathcal G}_h\eta^m\|\leq 1.
		\]
		This closes the induction argument and establishes
		\eqref{eq:global-discrete-error} for every time
		level in this parameter regime.
		
		\medskip
		\noindent
		\textbf{Step 5. Extension to the remaining
			parameter configurations.}
		
		We now consider the complementary regime
		$h+\tau>\delta$. In this situation, at least
		one of the following alternatives must occur:
		\[
		h>\frac{\delta}{2}
		\quad\text{or}\quad
		\tau>\frac{\delta}{2}.
		\]
		
		First, suppose that $h>\delta/2$.
		The discrete mass conservation law and the
		boundedness of the Ritz projection give
		\[
		\begin{aligned}
			\|\eta^n\|
			&\leq \|R_hu^n\|+\|u_h^n\|\\
			&=\|R_hu^n\|+\|u_h^0\|\\
			&\leq C.
		\end{aligned}
		\]
		By the inverse inequality in Lemma~2.3,
		\[
		\begin{aligned}
			\tau\|\bm{\mathcal G}_h\eta^n\|
			&\leq C\tau h^{-1}\|\eta^n\|\\
			&\leq \frac{CT}{\delta}.
		\end{aligned}
		\]
		Therefore,
		\[
		\|\eta^n\|+\tau\|\bm{\mathcal G}_h\eta^n\|
		\leq C.
		\]
		Since
		\[
		\mathcal E\geq h^{k+1}
		>\left(\frac{\delta}{2}\right)^{k+1},
		\]
		the desired estimate follows directly.
		
		It remains to consider the case
		$\tau>\delta/2$. To this end, we derive a
		uniform bound for the discrete gradient of
		the numerical solution in this parameter regime.
		
		Testing the fully discrete scheme (2.1) with
		$v_h=\hat u_h^n$ for $n\geq 2$ and taking
		the real part, we obtain
		\[
		\begin{aligned}
			\|\bm{\mathcal G}_h\hat u_h^n\|_{a_h}^2
			&=
			-\operatorname{Im}
			(D_\tau u_h^n,\hat u_h^n)+
			\lambda(|u_h^{n-1}|^2\hat u_h^n,
			\hat u_h^n).
		\end{aligned}
		\]
		By the discrete mass conservation law,
		\[
		\|\hat u_h^n\|\leq C,
		\quad
		\|D_\tau u_h^n\|\leq C\tau^{-1}.
		\]
		Furthermore, H\"older's inequality and
		Lemma~2.1 imply that
		\[
		\begin{aligned}
			(|u_h^{n-1}|^2\hat u_h^n,
			\hat u_h^n)&\leq
			\|u_h^{n-1}\|_{0,4}^2
			\|\hat u_h^n\|_{0,4}^2\\
			&\quad\leq
			C\|u_h^{n-1}\|\|\bm{\mathcal G}_hu_h^{n-1}\|
			\|\hat u_h^n\|
			\|\bm{\mathcal G}_h\hat u_h^n\|\\
			&\quad\leq
			C\|\bm{\mathcal G}_hu_h^{n-1}\|
			\|\bm{\mathcal G}_h\hat u_h^n\|.
		\end{aligned}
		\]
		
		Combining the above estimates with the uniform
		coercivity of $a_h(\cdot,\cdot)$ and applying
		Young's inequality, we derive
		\[
		\begin{aligned}
			\alpha_*
			\|\bm{\mathcal G}_h\hat u_h^n\|^2
			&\leq C\tau^{-1}
			+C\|\bm{\mathcal G}_hu_h^{n-1}\|
			\|\bm{\mathcal G}_h\hat u_h^n\|\\
			&\leq C\tau^{-1}
			+\frac{\alpha_*}{2}
			\|\bm{\mathcal G}_h\hat u_h^n\|^2+C\|\bm{\mathcal G}_hu_h^{n-1}\|^2.
		\end{aligned}
		\]
		It follows that
		\begin{equation}
			\|\bm{\mathcal G}_h\hat u_h^n\|
			\leq C\left(
			\tau^{-1/2}
			+\|\bm{\mathcal G}_hu_h^{n-1}\|
			\right),
			\quad 2\leq n\leq N.
			\label{eq:averaged-gradient-bound}
		\end{equation}
		
		The initialization, Lemma~3.1 and
		\eqref{eq:projection-boundedness} also guarantee
		that
		\[
		\|\bm{\mathcal G}_hu_h^0\|
		+\|\bm{\mathcal G}_hu_h^1\|
		\leq C.
		\]
		In particular,
		\[
		\|\bm{\mathcal G}_h\hat u_h^1\|\leq C.
		\]
		
		We now apply the transfer inequality in
		Lemma~2.4 to the sequence
		$\{\bm{\mathcal G}_hu_h^n\}_{n=0}^{N}$.
		By the linearity of $\bm{\mathcal G}_h$, we have
		\[
		\begin{aligned}
			\|\bm{\mathcal G}_hu_h^n\|
			&\leq
			2\sum_{j=1}^{n}
			\|\bm{\mathcal G}_h\hat u_h^j\|
			+\|\bm{\mathcal G}_hu_h^0\|\\
			&\leq C+
			C\sum_{j=2}^{n}
			\left(
			\tau^{-1/2}
			+\|\bm{\mathcal G}_hu_h^{j-1}\|
			\right).
		\end{aligned}
		\]
		Since $\tau>\delta/2$, it holds that
		\[
		\tau^{-1/2}\leq
		\left(\frac{2}{\delta}\right)^{1/2},
		\quad
		N=\frac{T}{\tau}<\frac{2T}{\delta}.
		\]
		Consequently, there exists a constant
		$C_\delta>0$, independent of $h$ and $\tau$,
		such that
		\[
		\|\bm{\mathcal G}_hu_h^n\|
		\leq C_\delta+
		C\sum_{j=1}^{n-1}\|\bm{\mathcal G}_hu_h^j\|.
		\]
		A recursive argument yields
		\[
		\begin{aligned}
			\|\bm{\mathcal G}_hu_h^n\|
			&\leq C_\delta(1+C)^{n-1}\\
			&\leq C_\delta
			\exp\left(\frac{2CT}{\delta}\right)
			\leq C.
		\end{aligned}
		\]
		Combining this estimate with
		\eqref{eq:projection-boundedness}, we obtain
		\[
		\begin{aligned}
			\|\bm{\mathcal G}_h\eta^n\|
			&\leq \|\bm{\mathcal G}_hR_hu^n\|
			+\|\bm{\mathcal G}_hu_h^n\|\\
			&\leq C.
		\end{aligned}
		\]
		Therefore,
		\[
		\|\eta^n\|+\tau\|\bm{\mathcal G}_h\eta^n\|
		\leq C.
		\]
		On the other hand,
		\[
		\mathcal E\geq \tau^2>\frac{\delta^2}{4},
		\]
		which implies that
		\[
		\|\eta^n\|+\tau\|\bm{\mathcal G}_h\eta^n\|
		\leq C\mathcal E.
		\]
		
		Collecting the estimates obtained for all parameter
		configurations, we conclude that
		\[
		\|\eta^n\|
		+\tau\|\bm{\mathcal G}_h\eta^n\|
		\leq C(h^{k+1}+\tau^2),
		\quad 0\leq n\leq N.
		\]
		This completes the proof.
	\end{proof}
\begin{theorem}
	\label{thm:optimal-convergence}
	Let $u$ be the exact solution of the nonlinear
	Schr\"odinger equation (1.1), and let
	$\{u_h^n\}_{n=0}^{N}$ be the numerical solution
	generated by the fully discrete mixed virtual
	element scheme (2.1). Under the aforementioned regularity assumptions
	and the mesh regularity conditions, for any
	fixed integer $k\geq 1$, the following optimal
	error estimate holds:
	\begin{equation}
		\max_{0\leq n\leq N}
		\|u^n-u_h^n\|
		\leq C(h^{k+1}+\tau^2),
		\label{eq:optimal-convergence}
	\end{equation}
	where $C$ is a positive constant independent of
	the spatial mesh size $h$ and the time step $\tau$.
	In particular, no coupling condition between
	$h$ and $\tau$ is required.
\end{theorem}
\begin{proof}
	Recalling the error decomposition
	\[
	u^n-u_h^n=\xi^n+\eta^n,
	\]
	and invoking the approximation property of the
	Ritz projection together with Lemma~3.2, we obtain
	\[
	\begin{aligned}
		\|u^n-u_h^n\|
		&\leq \|\xi^n\|+\|\eta^n\|\\
		&\leq Ch^{k+1}\|u^n\|_{k+1}
		+C(h^{k+1}+\tau^2)\\
		&\leq C(h^{k+1}+\tau^2).
	\end{aligned}
	\]
	Taking the maximum over all time levels gives
	\[
	\max_{0\leq n\leq N}
	\|u^n-u_h^n\|
	\leq C(h^{k+1}+\tau^2).
	\]
	The proof is complete.
\end{proof}
\section{Numerical Examples}
In this section, two numerical examples are presented
to assess the accuracy and conservation properties of
the proposed leapfrog mixed virtual element method.
The first example is designed to examine the spatial
convergence rates, while the second
one is devoted to the investigation of the discrete
conservation properties over long-time simulations.

\subsection{Example 1: Verification of convergence rates}

We consider the nonlinear Schrödinger equation with a source term on the unit square $\Omega=(0,1)^2$, subject to homogeneous Dirichlet boundary conditions. The equation is given by
\[
\begin{cases}
	\text{i}u_t+\Delta u+\lambda |u|^2u=f(x,y,t),
	& (x,y)\in\Omega,\quad t\in(0,T],\\
	u(x,y,t)=0,
	& (x,y)\in\partial\Omega,\quad t\in(0,T],\\
	u(x,y,0)=u_0(x,y),
	& (x,y)\in\Omega.
\end{cases}
\]
We take $\lambda=1$ and $T=1$. The exact solution is prescribed as
\[
u(x,y,t)=e^{-\text{i}t}\sin(\pi x)\sin(\pi y).
\]
Accordingly, the initial condition and the source term are given by
\[
u_0(x,y)=\sin(\pi x)\sin(\pi y),
\]
and
\[
\begin{aligned}
	f(x,y,t)={}&(1-2\pi^2)e^{-\text{i}t}
	\sin(\pi x)\sin(\pi y)+\lambda e^{-\text{i}t}\sin^3(\pi x)\sin^3(\pi y),
\end{aligned}
\]
respectively. The corresponding exact flux is
\[
\boldsymbol{\sigma}(x,y,t)
:=\nabla u(x,y,t)
=\pi e^{-\text{i}t}
\begin{pmatrix}
	\cos(\pi x)\sin(\pi y)\\
	\sin(\pi x)\cos(\pi y)
\end{pmatrix}.
\]

To investigate the convergence behavior of the proposed method, we measure the numerical errors of the scalar and flux variables at the final time $T$ by
\[
E_u(h,\tau):=\|u^N-u_h^N\|
\]
and
\[
E_\sigma(h,\tau):=
\|\boldsymbol{\sigma}^N-
\boldsymbol{\Pi}_h^{0,k}\boldsymbol{\sigma}_h^N\|,
\]
$\boldsymbol{\sigma}_h^N=\bm{\mathcal{G}}_{h}u_h^N$ and $\boldsymbol{\Pi}_h^{0,k}$ denotes the elementwise $L^2$-orthogonal projection onto the vector-valued polynomial space of degree $k$. We consider three types of meshes, namely uniform quadrilateral meshes, distorted quadrilateral meshes, and polygonal meshes, as illustrated in Fig.~1. Both $k=1$ and $k=2$ are considered. Our main interest in this example is the spatial convergence rates of the scalar and flux variables. Therefore, the time step is chosen sufficiently small so that the temporal discretization error is negligible compared with the spatial error. The numbers of elements are successively increased as $16$, $64$, $256$, and $1024$ for uniform quadrilateral meshes; $25$, $100$, $225$, $400$, and $625$ for distorted quadrilateral meshes; and $32$, $64$, $128$, $256$, and $512$ for polygonal meshes. The experimental convergence rate is calculated by
\[
\mathrm{Rate}=
\frac{\log\big(E(h_1,\tau)/E(h_2,\tau)\big)}
{\log(h_1/h_2)},
\]
where $h_1$ and $h_2$ denote two consecutive mesh sizes, and $E$ represents either $E_u$ or $E_\sigma$.

The numerical results are presented in Tables 1--6. For $k=1$, both the scalar and flux variables exhibit approximately second-order convergence in the $L^2$-norm on all three types of meshes. The convergence rates on uniform quadrilateral meshes are very close to 2, while those on distorted quadrilateral meshes are slightly lower on coarse meshes but improve as the mesh is refined. A similar convergence behavior is observed on polygonal meshes. For $k=2$, both variables achieve approximately third-order convergence, consistent with the theoretical order $k+1$. In particular, the results on uniform quadrilateral meshes show convergence rates close to 3. Although some deviations occur on coarse distorted quadrilateral meshes, the convergence rates gradually approach the expected order as the mesh is refined. The results on polygonal meshes also exhibit the expected third-order convergence for both variables. Overall, the numerical experiments demonstrate that the proposed method achieves the expected spatial convergence orders on different types of meshes.
\begin{figure}[htbp]
	\centering
	\begin{subfigure}[b]{0.32\textwidth}
		\centering
		\includegraphics[width=\linewidth]{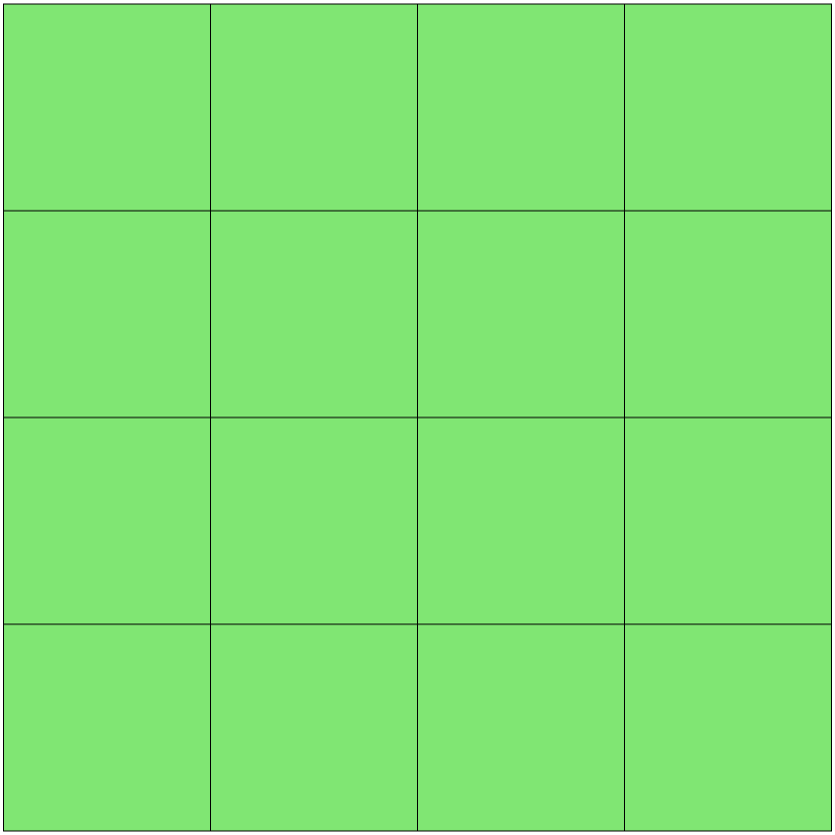}
		\caption{Uniform quadrilateral mesh}
		\label{fig:mesh1}
	\end{subfigure}
	\hfill
	\begin{subfigure}[b]{0.32\textwidth}
		\centering
		\includegraphics[width=\linewidth]{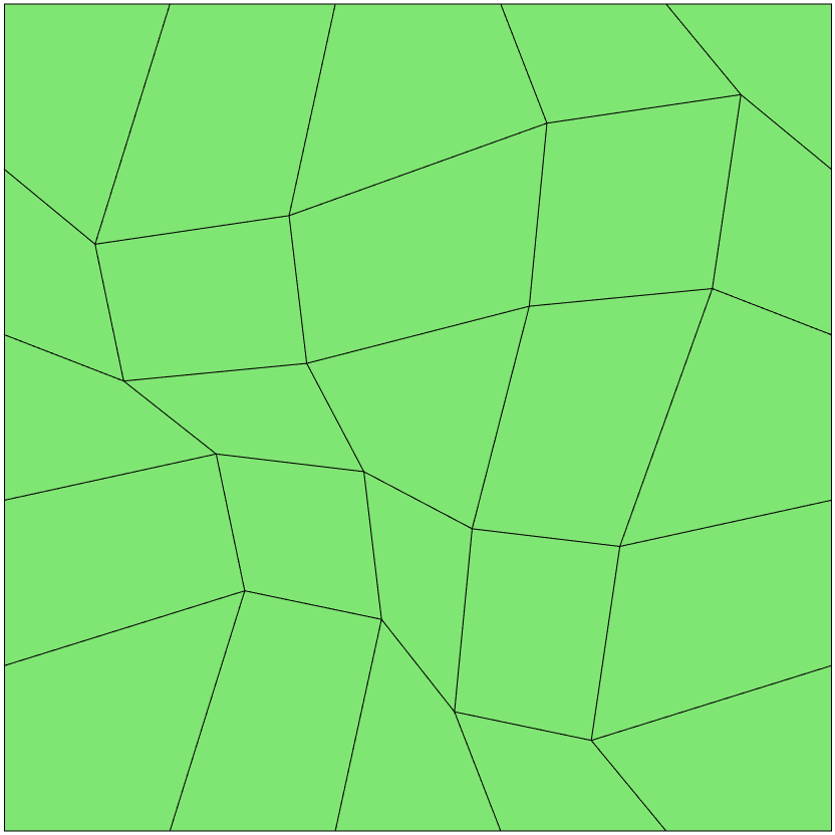}
		\caption{Distorted quadrilateral mesh}
		\label{fig:mesh2}
	\end{subfigure}
	\hfill
	\begin{subfigure}[b]{0.32\textwidth}
		\centering
		\includegraphics[width=\linewidth]{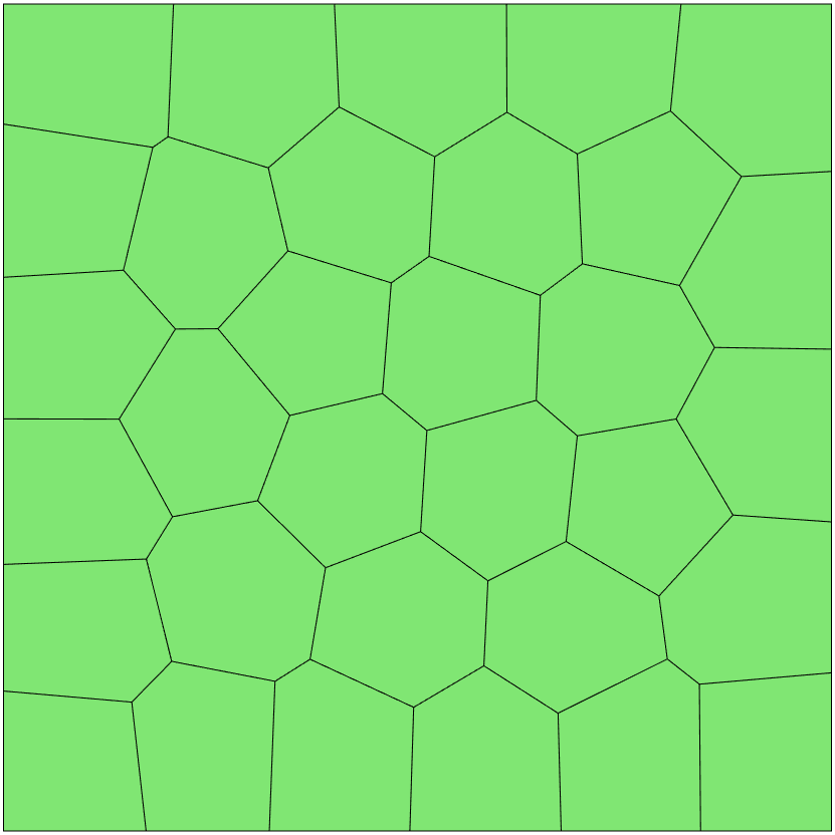}
		\caption{Polygonal mesh}
		\label{fig:mesh3}
	\end{subfigure}
	\caption{Different types of computational meshes.}
	\label{fig:meshes}
\end{figure}

\begin{table}[htbp]
	\centering
    \caption{Spatial convergence rates of the proposed method on
	uniform quadrilateral meshes for Example 1 with $k=1$.}
	\label{tab:example1-spatial-k1}
	\begin{tabular}{ccccc}
		\toprule
		Cell
		& $\|u^N-u_h^N\|$
		& Rate
		& $\|\boldsymbol{\sigma}^N-
		\boldsymbol{\Pi}_h^{0,k}
		\boldsymbol{\sigma}_h^N\|$
		& Rate\\
		\midrule
		$16$ & $3.0158\mathrm{e}{-02}$ & -- & $1.3680\mathrm{e}{-01}$ & -- \\
		$64$ & $7.5965\mathrm{e}{-03}$ & $1.9892$ & $3.3932\mathrm{e}{-02}$ & $2.0113$ \\
		$256$ & $1.9005\mathrm{e}{-03}$ & $1.9990$ & $8.4550\mathrm{e}{-03}$ & $2.0048$ \\
		$1024$ & $4.7516\mathrm{e}{-04}$ & $1.9999$ & $2.1118\mathrm{e}{-03}$ & $2.0013$ \\
		\hline
	\end{tabular}
\end{table}
\begin{table}[htbp]
	\centering
	\caption{Spatial convergence rates of the proposed method
		on distorted quadrilateral meshes for Example 1 with $k=1$.}
	\label{tab:distorted_mesh}
	\begin{tabular}{ccccc}
		\hline
		Cell
		& $\|u^N-u_h^N\|$
		& Rate
		& $\|\boldsymbol{\sigma}^N-
		\boldsymbol{\Pi}_h^{0,k}\boldsymbol{\sigma}_h^N\|$
		& Rate \\
		\hline
		25   & $2.4656\mathrm{e}{-02}$ & -- 
		& $1.1312\mathrm{e}{-01}$ & -- \\
		
		100  & $6.9022\mathrm{e}{-03}$ & 1.8368
		& $3.1250\mathrm{e}{-02}$ & 1.8559 \\
		
		225  & $3.1458\mathrm{e}{-03}$ & 1.9379
		& $1.4110\mathrm{e}{-02}$ & 1.9610 \\
		
		400  & $1.7857\mathrm{e}{-03}$ & 1.9683
		& $7.9783\mathrm{e}{-03}$ & 1.9820 \\
		
		625  & $1.1478\mathrm{e}{-03}$ & 1.9809
		& $5.1181\mathrm{e}{-03}$ & 1.9895 \\
		\hline
	\end{tabular}
\end{table}
\begin{table}[htbp]
	\centering
	\caption{Spatial convergence rates of the proposed method
		on polygonal meshes for Example 1 with $k=1$.}
	\label{tab:polygonal_mesh}
	\begin{tabular}{ccccc}
		\hline
		Cell
		& $\|u^N-u_h^N\|$
		& Rate
		& $\|\boldsymbol{\sigma}^N-
		\boldsymbol{\Pi}_h^{0,k}\boldsymbol{\sigma}_h^N\|$
		& Rate \\
		\hline
		32   & $1.4354\mathrm{e}{-02}$ & --
		& $6.1397\mathrm{e}{-02}$ & -- \\
		
		64   & $6.9065\mathrm{e}{-03}$ & 2.1109
		& $3.0072\mathrm{e}{-02}$ & 2.0595 \\
		
		128  & $3.4484\mathrm{e}{-03}$ & 2.0040
		& $1.4861\mathrm{e}{-02}$ & 2.0338 \\
		
		256  & $1.6738\mathrm{e}{-03}$ & 2.0857
		& $7.3282\mathrm{e}{-03}$ & 2.0399 \\
		
		512  & $8.2485\mathrm{e}{-04}$ & 2.0418
		& $3.6626\mathrm{e}{-03}$ & 2.0012 \\
		\hline
	\end{tabular}
\end{table}
\begin{table}[htbp]
	\centering
	\caption{Spatial convergence rates of the proposed method on uniform quadrilateral meshes for Example 1 with $k=2$.}
	\label{tab:square_k2}
	\begin{tabular}{ccccc}
		\hline
		Cell
		& $\|u^N-u_h^N\|$
		& Rate
		& $\|\boldsymbol{\sigma}^N-\boldsymbol{\Pi}_h^{0,k}\boldsymbol{\sigma}_h^N\|$
		& Rate \\
		\hline
		16   & $3.7639\mathrm{e}{-03}$ & --
		& $1.7725\mathrm{e}{-02}$ & -- \\
		64   & $4.7799\mathrm{e}{-04}$ & 2.9772
		& $2.1632\mathrm{e}{-03}$ & 3.0345 \\
		256  & $5.9945\mathrm{e}{-05}$ & 2.9953
		& $2.6764\mathrm{e}{-04}$ & 3.0149 \\
		1024 & $7.4986\mathrm{e}{-06}$ & 2.9989
		& $3.3357\mathrm{e}{-05}$ & 3.0042 \\
		\hline
	\end{tabular}
\end{table}
\begin{table}[htbp]
	\centering
	\caption{Spatial convergence rates of the proposed method on distorted quadrilateral meshes for Example 1 with $k=2$.}
	\label{tab:distorted_k2}
	\begin{tabular}{ccccc}
		\hline
		Cell
		& $\|u^N-u_h^N\|$
		& Rate
		& $\|\boldsymbol{\sigma}^N-\boldsymbol{\Pi}_h^{0,k}\boldsymbol{\sigma}_h^N\|$
		& Rate \\
		\hline
		25  & $3.0302\mathrm{e}{-03}$ & --
		& $1.5507\mathrm{e}{-02}$ & -- \\
		
		100 & $4.7050\mathrm{e}{-04}$ & 2.6872
		& $2.2738\mathrm{e}{-03}$ & 2.7697 \\
		
		225 & $1.4536\mathrm{e}{-04}$ & 2.8969
		& $6.8582\mathrm{e}{-04}$ & 2.9561 \\
		
		400 & $6.2249\mathrm{e}{-05}$ & 2.9479
		& $2.8930\mathrm{e}{-04}$ & 3.0004 \\
		
		625 & $3.2096\mathrm{e}{-05}$ & 2.9686
		& $1.4780\mathrm{e}{-04}$ & 3.0098 \\
		\hline
	\end{tabular}
\end{table}
\begin{table}[htbp]
	\centering
	\caption{Spatial convergence rates of the proposed method on polygonal meshes for Example 1 with $k=2$.}
	\label{tab:polygonal_k2}
	\begin{tabular}{ccccc}
		\hline
		Cells
		& $\|u^N-u_h^N\|$
		& Rate
		& $\|\boldsymbol{\sigma}^N-\boldsymbol{\Pi}_h^{0,k}\boldsymbol{\sigma}_h^N\|$
		& Rate \\
		\hline
		32  & $1.1540\mathrm{e}{-03}$ & --
		& $5.3819\mathrm{e}{-03}$ & -- \\
		
		64  & $3.9350\mathrm{e}{-04}$ & 3.1044
		& $1.8551\mathrm{e}{-03}$ & 3.0733 \\
		
		128 & $1.3646\mathrm{e}{-04}$ & 3.0557
		& $6.4541\mathrm{e}{-04}$ & 3.0464 \\
		
		256 & $4.6794\mathrm{e}{-05}$ & 3.0883
		& $2.2434\mathrm{e}{-04}$ & 3.0491 \\
		
		512 & $1.6422\mathrm{e}{-05}$ & 3.0213
		& $7.8624\mathrm{e}{-05}$ & 3.0253 \\
		\hline
	\end{tabular}
\end{table}
\subsection{Example 2: Mass and Energy Conservation}

In this example, we investigate the long-time conservation
properties of the proposed mixed virtual element
method. We consider the nonlinear Schrödinger equation
\[
\text{i}u_t+\Delta u+\lambda |u|^2u=0,
\quad (x,y)\in\Omega=(0,1)^2,
\]
subject to homogeneous Dirichlet boundary conditions.
The initial condition is given by
\[
u_0(x,y)=\sin(\pi x)\sin(\pi y)e^{\text{i}(x+y)}.
\]

Both the focusing case ($\lambda=1$) and the defocusing
case ($\lambda=-1$) are considered. The numerical
experiments are performed using the $k=1$ mixed
virtual element discretization combined with the leapfrog
time-stepping scheme. The final time and time step are
chosen as $
T=10,\tau=0.01,
$
which gives a total of $N_t=1000$ time steps. To examine the influence of mesh geometry on the
conservation properties, we perform the computations
on three types of meshes: uniform quadrilateral meshes,
distorted quadrilateral meshes, and general polygonal
meshes. Each mesh consists of 256 elements. In
particular, the uniform and distorted quadrilateral
meshes are generated using a $16\times16$ partition,
while the polygonal mesh contains 256 polygonal
elements. During the computation, we monitor the discrete mass
$M_h^n=\|u_h^n\|^2$ and the two-level discrete
energy
$E_h^n=\frac{1}{2}\left(
\|\bm{\mathcal G}_hu_h^n\|_{a_h}^2+
\|\bm{\mathcal G}_hu_h^{n-1}\|_{a_h}^2
\right)
-\frac{\lambda}{2}\int_\Omega
|u_h^n|^2|u_h^{n-1}|^2\text{d}\boldsymbol{x}$.
To assess the conservation properties of the numerical
scheme, we also compute the relative changes in mass and
energy, defined respectively by
$\delta_M^n=\frac{|M_h^n-M_h^0|}{|M_h^0|}$
and
$\delta_E^n=\frac{|E_h^n-E_h^1|}{|E_h^1|}$. Here, $M_h^0$ denotes the initial discrete mass, while
$E_h^1$ is the first-level leapfrog discrete energy.
These quantities are used to measure the deviations
of the discrete mass and energy from their initial
values throughout the computation.

Figures~2--4 show the numerical results obtained on
the three types of meshes. It can be observed that,
for both the focusing and defocusing cases, the
discrete mass and the leapfrog discrete energy remain
nearly constant throughout the computational interval.
Although small fluctuations can be seen in the relative
mass and energy variations, their magnitudes remain
very small. For the uniform rectangular and distorted
quadrilateral meshes, the relative variations are
generally around $10^{-13}$ or smaller. On polygonal
meshes, they are also maintained at a small level,
with the relative variations being approximately
$10^{-14}$ in the displayed results. The results indicate that the proposed method exhibits
good mass and energy conservation properties on all
three types of meshes considered. In particular,
changes in the mesh geometry do not lead to any
significant deterioration in the conservation behavior
during the numerical simulation.

\begin{figure}[p]
	\centering
	
	% First figure: lambda = -1
	\begin{subfigure}{0.95\textwidth}
		\centering
		\includegraphics[
		width=0.82\textwidth,
		height=0.36\textheight,
		keepaspectratio
		]{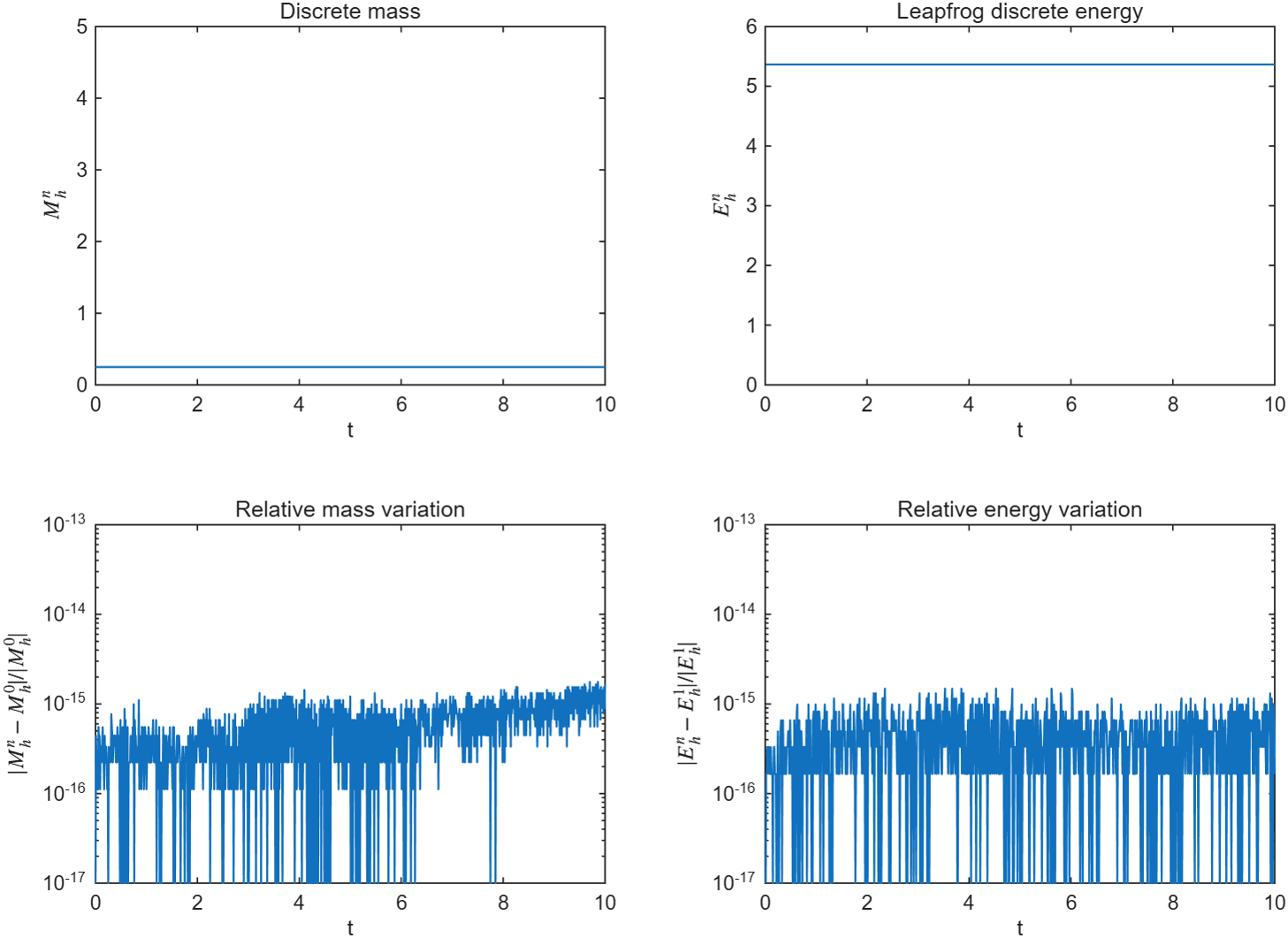}
		\caption{Focusing case ($\lambda=1$).}
		\label{fig:conservation_rectangular_minus}
	\end{subfigure}
	
	\vspace{0.3cm}
	
	% Second figure: lambda = +1
	\begin{subfigure}{0.95\textwidth}
		\centering
		\includegraphics[
		width=0.82\textwidth,
		height=0.36\textheight,
		keepaspectratio
		]{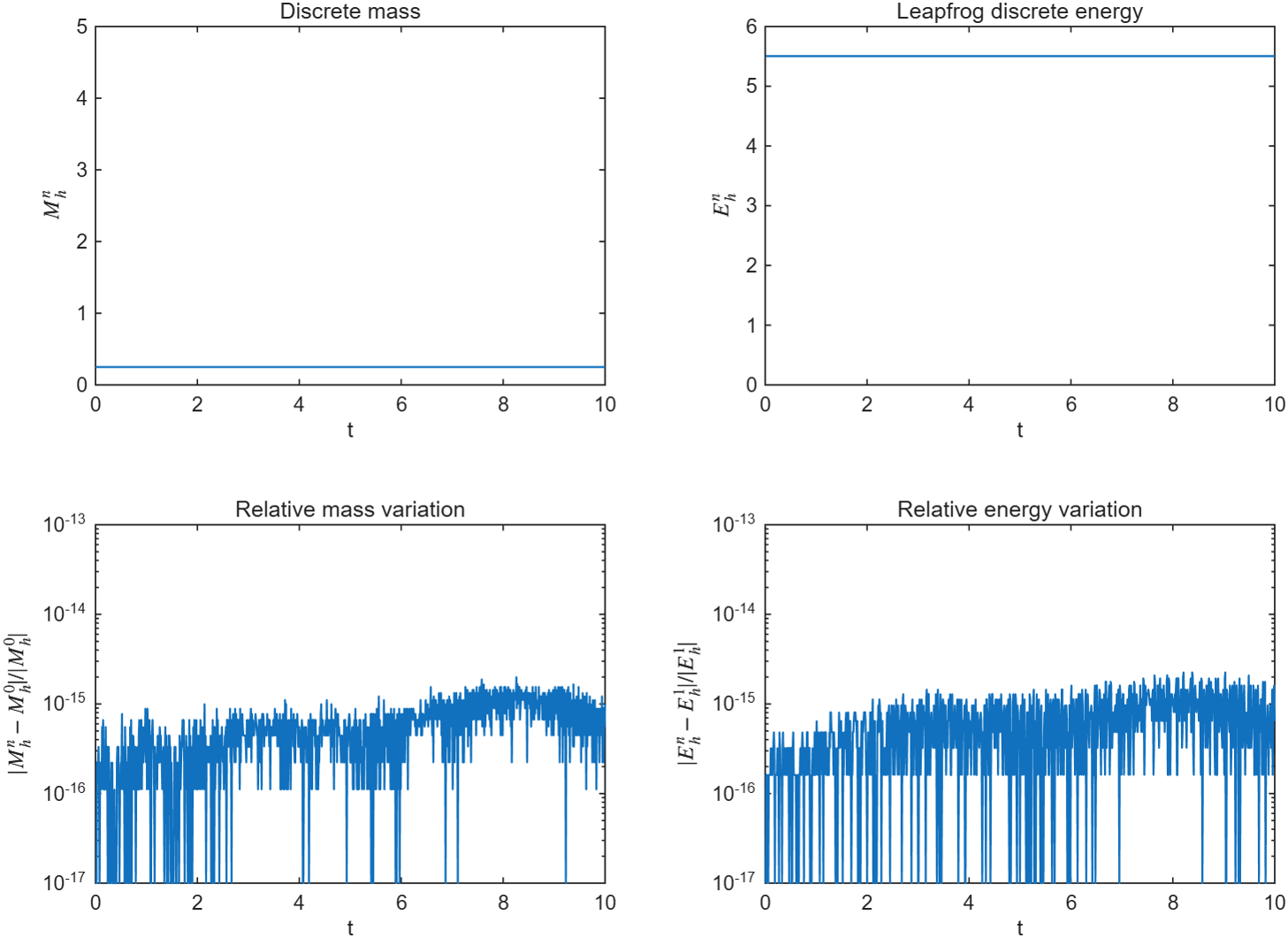}
		\caption{Defocusing case ($\lambda=-1$).}
		\label{fig:conservation_rectangular_plus}
	\end{subfigure}
	
	\caption{Mass and energy conservation on uniform quadrilateral meshes
		for the focusing and defocusing cases.}
	\label{fig:conservation_rectangular}
\end{figure}

\begin{figure}[p]
	\centering
	
	% Defocusing case
	\begin{subfigure}{0.95\textwidth}
		\centering
		\includegraphics[
		width=0.82\textwidth,
		height=0.36\textheight,
		keepaspectratio
		]{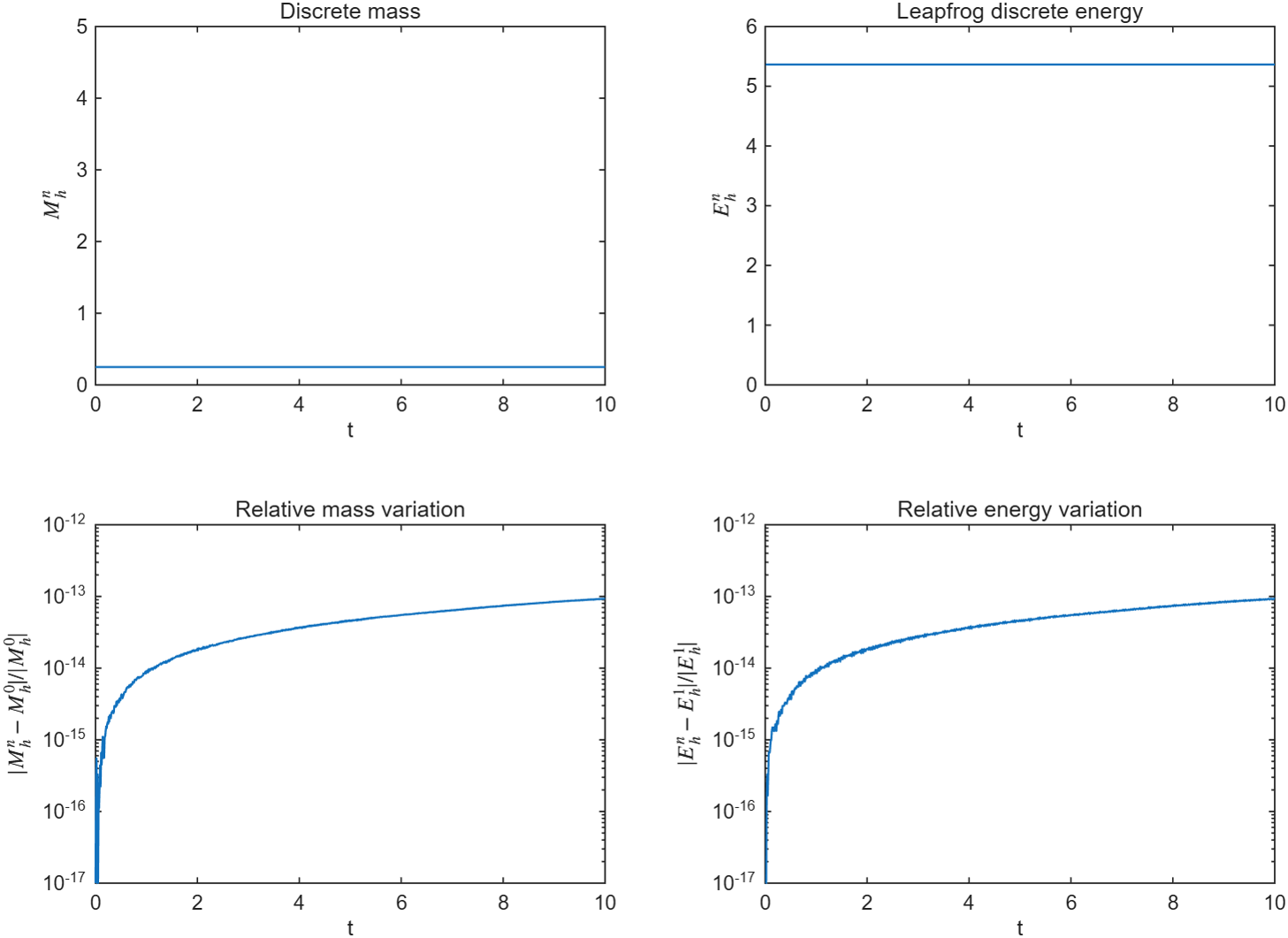}
		\caption{Focusing case ($\lambda=1$).}
		\label{fig:conservation_distorted_minus}
	\end{subfigure}
	
	\vspace{0.3cm}
	
	% Focusing case
	\begin{subfigure}{0.95\textwidth}
		\centering
		\includegraphics[
		width=0.82\textwidth,
		height=0.36\textheight,
		keepaspectratio
		]{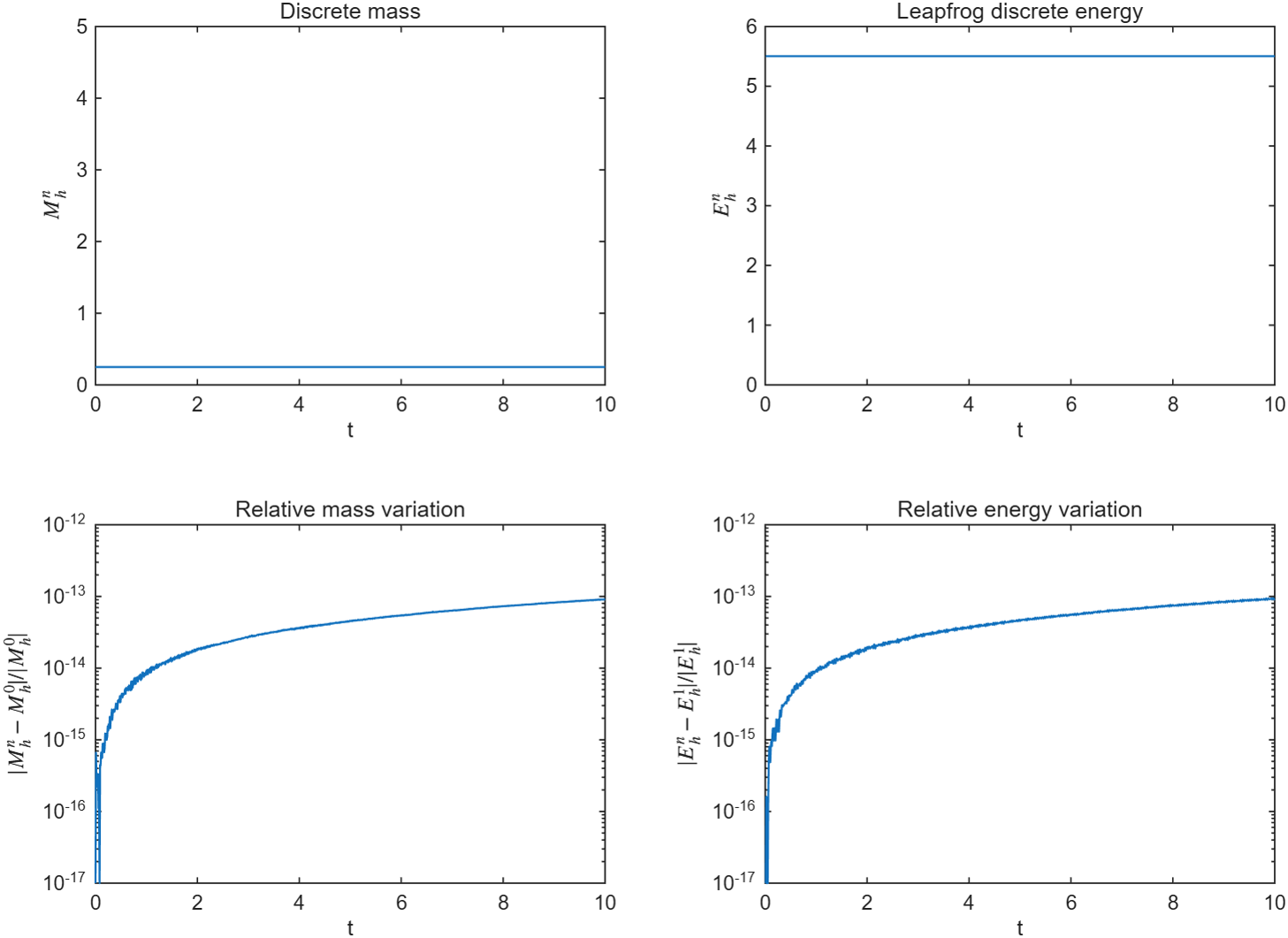}
		\caption{Defocusing case ($\lambda=-1$).}
		\label{fig:conservation_distorted_plus}
	\end{subfigure}
	
	\caption{Mass and energy conservation on distorted
		quadrilateral meshes for the focusing and defocusing cases.}
	\label{fig:conservation_distorted}
\end{figure}

\begin{figure}[p]
	\centering
	
	% Defocusing case
	\begin{subfigure}{0.95\textwidth}
		\centering
		\includegraphics[
		width=0.82\textwidth,
		height=0.36\textheight,
		keepaspectratio
		]{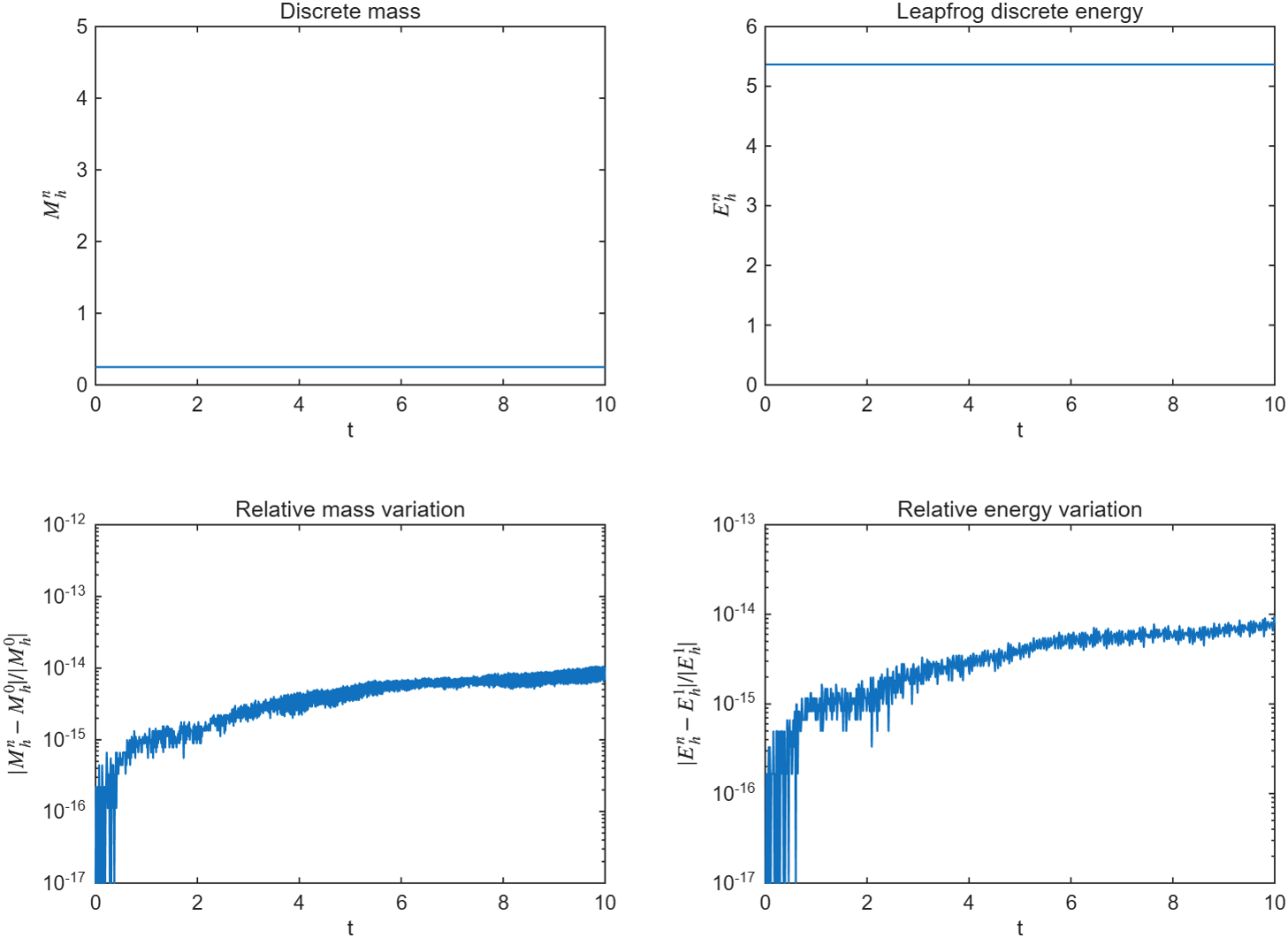}
		\caption{Focusing case ($\lambda=1$).}
		\label{fig:conservation_polygon_minus}
	\end{subfigure}
	
	\vspace{0.3cm}
	
	% Focusing case
	\begin{subfigure}{0.95\textwidth}
		\centering
		\includegraphics[
		width=0.82\textwidth,
		height=0.36\textheight,
		keepaspectratio
		]{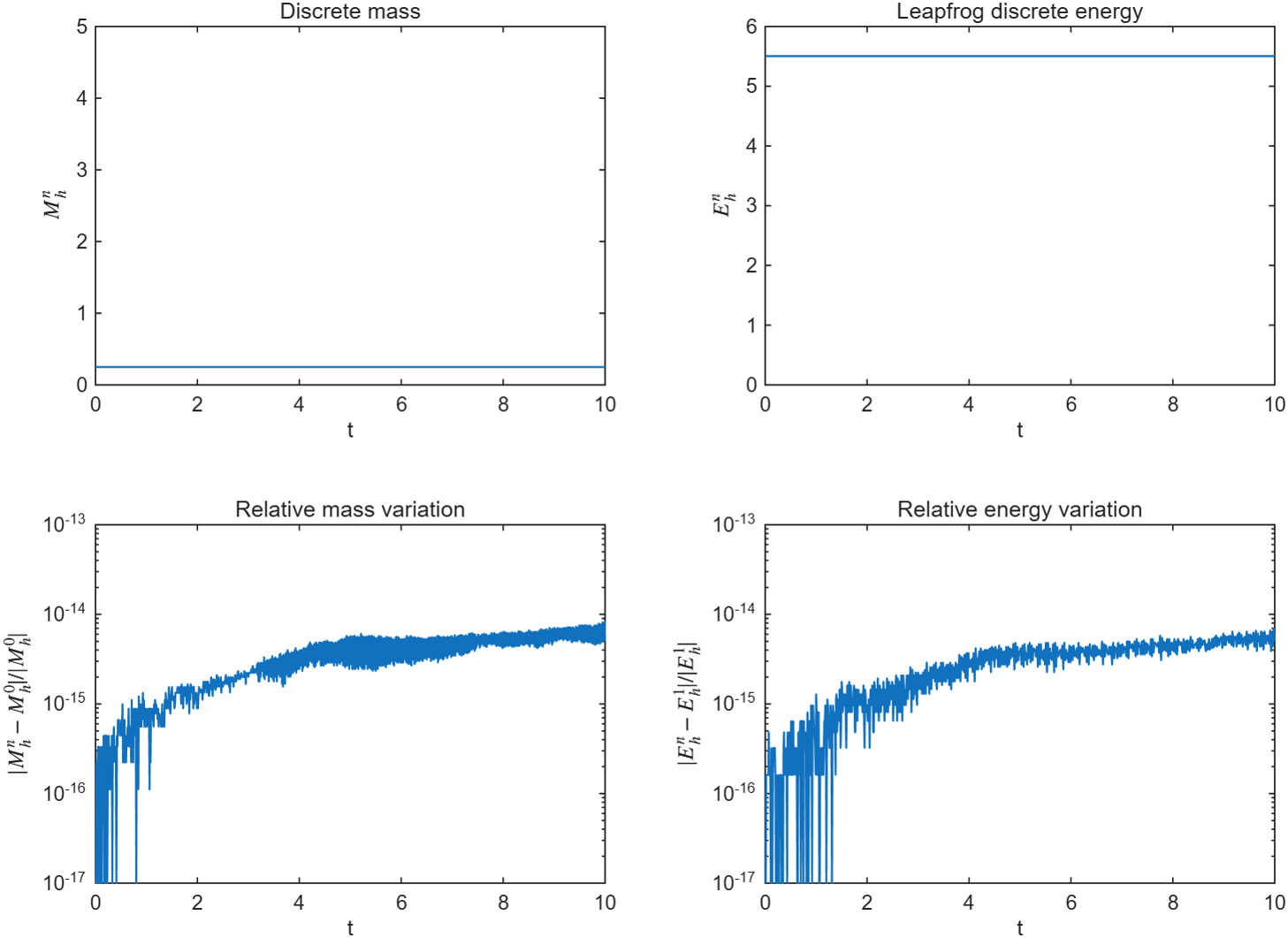}
		\caption{Defocusing case ($\lambda=-1$).}
		\label{fig:conservation_polygon_plus}
	\end{subfigure}
	
	\caption{Mass and energy conservation on polygonal meshes
		for the focusing and defocusing cases.}
	\label{fig:conservation_polygon}
\end{figure}

\section{Conclusions}
In this paper, we have developed a fully discrete mixed virtual element method for the nonlinear Schrödinger equation on polygonal meshes. We have established the discrete mass and leapfrog energy conservation properties and derived an unconditional optimal error estimate without any coupling condition between $h$ and $\tau$. The error analysis relies on several important tools, including a discrete Ladyzhenskaya inequality, inverse inequalities for virtual element functions, a discrete gradient estimate, a shift inequality, and the discrete Gronwall inequality. By considering separately the cases $\tau\leq h$ and $\tau>h$, we obtain the expected optimal convergence result. Numerical experiments confirm the theoretical spatial convergence orders for both scalar and flux variables on different types of meshes, as well as the good conservation behavior of the proposed scheme. Future work will focus on the error analysis of the flux variable and the extension to three-dimensional problems.

\section*{Declaration of competing interest}
The authors declare that they have no known competing financial interests or personal relationships that could have appeared to influence the work reported in this paper.

\section*{Data availability}
Data will be made available on request.

\section*{Acknowledgments}
This work is supported by the Doctoral Starting Foundation of Pingdingshan University (No. PXY-BSQD2023022) and the Key Scientific Research Project of Higher Education Institutions in Henan Province (No. 27AQ110008).

\end{document}